\documentclass{amsart}
\usepackage{graphicx} 
\usepackage{amssymb}
\usepackage{amsmath}
\usepackage{csquotes}
\usepackage{tabularx}
\usepackage{hyperref}
\usepackage{mathtools}
\usepackage{rotating}
\usepackage{tikz-cd}
\usetikzlibrary{trees}
\usepackage[a4paper, total={6in, 8in}]{geometry}
\usepackage{url}
\usepackage{theoremref}
\usepackage[T1]{fontenc}
\usepackage{mathpazo}
\usepackage{comment}
\usepackage{eulervm}
\usepackage{epigraph}
\usepackage[style=alphabetic, maxbibnames=99]{biblatex}
\DeclareMathOperator{\gr}{gr}
\newcommand{\Syl}{\mathrm{Syl}}
\newcommand{\GL}{\mathrm{GL}}
\theoremstyle{definition}
\newtheorem{Def}{Definition}[section]
\newtheorem{Prop}[Def]{Proposition}

\newtheorem{Lem}[Def]{Lemma}
\newtheorem{Thm}[Def]{Theorem}
\newtheorem{Kor}[Def]{Corollary}

\title{Computing a Chow Ring that is not generated by Chern Classes}
\author{Alexander Ziegler}
\bibliography{sources}
\begin{document}

\begin{abstract}
This article extends an existing computation strategy for Chow rings of motivic étale classifying spaces of finite groups to the case where they are not generated by Chern classes. This extension is intrinsically algebro-geometric by lifting classes from algebraic \(K_0\). It allows us to identify whether the new classes are transferred Chern classes or not. We present the strategy using the example of the group of order 32 and index 44 in GAP's SmallGroups library, and it can be used to generate more examples quickly. 
\end{abstract}
\maketitle
\section{Introduction}\label{sec:intro}
In \cite{toold}, Totaro assigns to every linear algebraic group \(G\) over a base field \(k\)
an ind-scheme \((U_i/G)_{i\in\mathbb{N}}=:BG\), the motivic étale classifying space of \(G\), which is ind-smooth over \(k\).
He then defines an associated
Chow ring \(CH^*(BG)\) by taking the Chow ring of each \(U_i/G\) and showing that for a fixed \(j\) the Chow groups \(CH^j(U_i/G)\) become constant for all \(i\gg j\). In this context we will care mostly about finite groups, which are interpreted as discrete linear algebraic groups over \(\mathbb{C}\). In \cite[Section 4]{MorVo}, Morel and Voevodsky independently came up with another definition of the motivic étale classifying space which is equivalent in their motivic homotopy
category.

There are many interesting computations of Chow rings of motivic étale classifying spaces of finite groups covered in the literature, but only a few deal with cases where the Chow ring is not generated by Chern classes. Totaro determines in \cite[Proposition 12.1]{toold} the mod 2 Chow ring of \(S_n\) which is not generated by Chern classes for \(n=6\). In \cite[Theorem 14.3]{To14} he computes the mod \(p\) Chow rings of 13 of the 15 \(p\)-groups of order \(p^4\) with \(p\geq 5\) by showing that the cycle class map is an isomorphism. Those for the groups of index 9 or 10 in the SmallGroups library \cite{SmallGrp} are not generated by Chern classes. 

The part of a Chow ring that is not generated by Chern classes is still largely mysterious. For example, only one group is known whose Chow ring is not generated by transferred Chern classes. This example, the extraspecial group \(2_+^{1+6}\), was discovered by Guillot in \cite{add}. Furthermore, it is unknown
whether Chow rings of finite groups are always finitely generated. A counterexample would admit infinitely many generators
that are not Chern classes. All of this to say, a thorough investigation into Chow rings of finite groups that are not generated by Chern classes would bring insight into these questions and into Chow rings of classifying spaces as a whole.

In this article we outline a general method to compute Chow rings of classifying spaces of finite groups, even when they
are not generated by Chern classes. We construct the relevant classes
from \(K_0\) rather than using the cycle class map and lifting topological classes. This is different from the previous computations and it is useful as the cycle class map is generally neither injective nor surjective. Our method is a natural continuation of work by the author in \cite{PreXX}. We present it using the
example of the finite group of order 32 and index 44 in the SmallGroups library \cite{SmallGrp}. We should note that this method is subject to the same limitations as the one in \cite{PreXX}, i.e., the existence of faithful representations of low degree and algebraic cycles being detected on some proper subgroup.

Let \(G\) now be a group and \(R(G)\) its ring of complex representations.
To perform our computations, we first calculate the associated graded \(\gr_\gamma^* R(G)\) in low degrees.
By a result of Karpenko and Merkurjev in \cite[Corollaries 4.8, 4.9]{KaMe}, there is a natural comparison map 
\(\gr_\gamma^* R(G)\to \gr_\mathrm{geom}^* R(G),\)
which is an isomorphism up to degree 1, and if it is injective up to degree i, then it is surjective up to degree \(i+1\).
We use this to determine \(\gr_\mathrm{geom}^* R(G)\) in low degrees. Here we extend the method from \cite{PreXX}
as the map will not be an isomorphism in our case. We determine a non-trivial kernel in degree 2 
by showing that its elements are transfers of terms that vanish in \(\gr_\mathrm{geom}^*\). Note that transfers are well-defined for \(\gr_\mathrm{geom}^*\) but not for \(\gr_\gamma^*\).
We then proceed as in \cite{PreXX}.
The associated graded \(\gr_\mathrm{geom}^* R(G)\)
is the main diagonal of the \(E_\infty\)-page of the motivic Atiyah--Hirzebruch spectral sequence. From this
we calculate low-degree parts of the main diagonal of the \(E_2\)-page, which are Chow groups. Using regularity and detection
results by Totaro, we get a presentation of the mod \(p\) Chow ring.

The structure of this text is the following.
We will use \autoref{ch:tool} to introduce our computational toolkit. In \autoref{sec:basics}, we give a definition of the Chow ring of the classifying space of an affine group scheme \(G\). In \autoref{sec:filter}, we introduce the \(\gamma\)- and the geometric filtration on the representation ring \(R(G)\) and relate them via a natural map \(\gr_\gamma^*\to \gr_\mathrm{geom}^*\) stemming from \cite[Corollaries 4.8, 4.9]{KaMe}.
In \autoref{sec:mot}, we state the natural surjection \(CH^*\to\gr_\mathrm{geom}^*\) stemming from the motivic Atiyah--Hirzebruch spectral sequence and give two results of Totaro on the kernel in low degree. Then, in \autoref{sec:control}
we state a detection and a regularity result by Totaro that will be used to control the high degrees of the mod \(p\)
Chow ring.

Next, in \autoref{sec:quat}, we compute the integral Chow rings of generalized quaternion groups of order \(2^{n+1}\) which will be used for restriction arguments in our main computation.

Then, in \autoref{sec:main}, we provide the computation of the mod 2 Chow ring of \texttt{SmallGroup(32,44)}. 
We begin in \autoref{sec:rep} by stating the representation ring of the group.
In \autoref{sec:deg1}
and \autoref{sec:deg2}, we determine the first two integral Chow groups via \(gr_\mathrm{geom}^*\) and restriction and transfer arguments. In \autoref{sec:assoc3}, we determine \(gr_\mathrm{geom}^3\), which is not generated by Chern classes, together 
with restrictions of the new generators. Finally, in \autoref{sec:chow}, we determine the entire mod 2 Chow ring from the previous computations, a description of the first non-trivial differential in the Atiyah--Hirzebruch spectral sequence and restriction arguments.

\subsection*{Relationship to the Author's Thesis}
This text covers material from the author's thesis, namely \cite[Chapters 2,4]{zphd}. Most parts are directly lifted with some
editing to shorten the text and some corrections.  In particular, this text omits the exact computations of restrictions of Chern classes, computations involving universal polynomials and computations in \cite{SAGEMATH}. For these details, we refer the reader to \cite{zphd}. We identified a small error which we corrected in \thref{prop:repg}. As a result, there were a few computation steps in \autoref{sec:main} that we had to marginally adjust and the relation for \(c_2(\rho)\) in \thref{lem:deg2}
is slightly different, but the vast majority of the computation is unchanged. 
The identification of generators using transfers is new and not covered in the thesis.
\subsection*{AI Statement}
AI was used in this paper exclusively for surface-level proofreading. To be precise, we used it to check spelling and grammar, check for obvious mathematical mistakes such as mismatched notation or elementary arithmetic errors and check the correctness of the bibliography. For this we used OpenAI's ChatGPT Model GPT-6 Astra. The mathematical reasoning and both the mathematical and prose writing are the author's. The author’s thesis \cite{zphd} and code \cite{GGCR}, which form the basis for this work, were completed entirely without the use of any AI tools.
 \subsection*{Acknowledgments}
This work was carried out as part of a Ph.D. project supervised by Matthias Wendt and Marcus Zibrowius.
I wish to thank them for their guidance. I am deeply indebted to Matthias Wendt, who suggested this topic and provided key ideas.
\subsection*{Funding}
The author was funded by the DFG Research Training Group 2240: \emph{Algebro-Geometric Methods in
Algebra, Arithmetic and Topology} while working on this project.

\section{Definitions and Computational Tools}\label{ch:tool}

The goal of this section is to state the definition of a Chow ring of a classifying space
of an affine group scheme as introduced by Totaro and to state a range of tools that we need to compute it for small finite groups. 

We will keep this section very light on details. We omit the proofs and constructions that are not
necessary to perform our computations. We will always give pointers towards texts that explore these objects in more detail. In the sequel, all schemes are separated and of finite type over a fixed base field \(k\). Furthermore, \(G\) will always be an affine group scheme over \(k\). It suffices for the purposes of this text to consider the case of finite discrete groups over \(\mathbb{C}\). Representations of \(G\) will always mean \(k\)-linear representations of finite degree. Lastly, \(p\) will always denote a prime number.

\subsection{ Chow Rings of Classifying Spaces}\label{sec:basics}
This subsection will very briefly introduce Chow rings of motivic étale classifying spaces as introduced by Totaro in \cite{toold}. For a more detailed account, we strongly recommend Totaro's book \cite[Chapter 2]{To14}, as it is the main source for this subsection.

\begin{Thm}\thlabel{thm:defthm}
    For any natural number \(i\), there exists a \(k\)-vector space \(V\) of finite dimension with an action \(G\to \GL(V)\), i.e., a \(k\)-linear representation of \(G\), and a closed \(G\)-invariant subscheme \(S\leq V\)  such that \(G\) acts freely on \(V-S\), \((V-S)/G\) exists as a smooth scheme
    and \(S\) is of codimension greater than \(i\). Furthermore, the graded ring 
    \(CH^*((V-S)/G)\) is independent of the choice of \(V,S\) up to degree \(i\).
\end{Thm}
\begin{proof}
    See \cite[Theorem 2.5]{To14} for a proof. A note on the smoothness of \((V-S)/G\) is directly above loc.\ cit.
\end{proof}
\begin{Def}
    The Chow ring of the motivic étale classifying space \(BG\) is defined as
    \[CH^j(BG)\coloneq CH^j((V-S)/G)\]
    for \(j<i\) by varying \(i\) and choosing \(V,S\) according to \thref{thm:defthm}. We obtain a commutative graded ring \(CH^*(BG)\).
\end{Def}

The functor \(G\to CH^*(BG)\) is contravariant (restriction) where the target category is commutative graded rings. For inclusions of closed subgroup schemes of finite index, it is covariant (transfer) where the target category is graded
abelian groups. In fact, it is a Mackey functor; see \cite[Section 2.5]{To14}. This also gives us

\begin{Prop}\thlabel{lem:chtors}
    Let \(G\) be a finite group. Then \(CH^i(BG)\) with \(i\geq 1\) is \(\# G\)-torsion.
\end{Prop}
\begin{proof}
    This follows from \cite[Lemma 2.15 (ii)]{To14}.
\end{proof}

If we suppose \(k=\mathbb{C}\), there is a cycle class map
\[CH^*(BG)\to H^{2*}(BG(\mathbb{C}),\mathbb{Z}),\]
which is natural with respect to restriction. This is very useful, as the cohomology of finite groups is very computable. 
In general, the cycle class map is neither injective nor surjective, but we have the following useful fact in degrees 1 and 2.

\begin{Prop}\thlabel{prop:deg1}
    Let \(G\) be a finite discrete group over \(\mathbb{C}\).
    \[CH^1(BG)\cong H^2(BG,\mathbb{Z})\cong \mathrm{Hom}(G,\mathbb{C}^\times)\]
    and 
    \[CH^2(BG)\to H^4(BG,\mathbb{Z})\]
    is injective.
\end{Prop}
\begin{proof}
    The isomorphism in degrees \(1\to 2\) has been proven in \cite[Lemma 2.26]{To14} and the injectivity in \(2\to 4\) has been proven in
    \cite[Lemma 15.1]{To14}.
\end{proof}

We finish this section by describing how direct products with cyclic groups satisfy a Künneth formula.
\begin{Lem}\thlabel{lem:elab}
    Suppose \(G\) is an affine group scheme of finite type over \(\mathbb{C}\) and \(C_n\) is a cyclic group of order \(n\) generated by \(x\in C_n\). Then
    \[CH^*(B(G\times C_n))\cong CH^*(BG)\otimes_\mathbb{Z} CH^*(BC_n)\cong CH^*(BG)[X]/(nX).\]
    Here \(X\) is the first Chern class of the map \(C_n\to \mathbb{C}^\times\) that sends \(x\) to the \(n\)-th primitive root of unity \(\zeta_n\). In particular, the cycle class map is injective for finite abelian groups.
\end{Lem}
\begin{proof}
    The Künneth property of cyclic groups has been proven in \cite[Lemma 2.12]{To14}. The computation of \(CH^*(BC_n)\) is given in \cite[Theorem 2.10]{To14}.
\end{proof}

\subsection{Filtrations on the Representation Ring}\label{sec:filter}
This section will be used to introduce two filtrations on the \(k\)-linear representation ring \(R(G)\) of an affine group scheme \(G\) of finite type over a base field \(k\). Representations will always be of finite degree and \(k\)-linear.

The \(\gamma\)-filtration is very computable and it is our main lever to achieve our computations.
The geometric filtration, as introduced in \cite{To14} and independently in \cite{KaMe}, is a much better approximation of the Chow ring that stems from the motivic Atiyah--Hirzebruch spectral sequence. It is a priori very difficult to compute. Luckily the two filtrations coincide in the zeroth and first 
steps. In all further steps, the \(\gamma\)-filtration is a subset of the geometric filtration. Using restriction arguments, one can determine the geometric filtration from the \(\gamma\)-filtration in many cases.

The crux of this work is to compute as much as one can using the \(\gamma\)-filtration, determine from this the geometric filtration and from this \(CH^*(BG)\) in low degrees,
such that the tools from \autoref{sec:control} take care of the high degrees. To this end we used the upcoming definitions and propositions up to and including \thref{Prop:lowfilt} to write \cite{GAP4} and \cite{SAGEMATH} code in \cite{GGCR} to compute the low degrees of the associated graded algebras to the \(\gamma\)- and the geometric filtration. The success of this code is dependent on the success of the restriction arguments mentioned in the paragraph above.

For a more detailed account of \(\gamma\)-filtrations on representation rings, we recommend \cite{Ch20}.  In the sequel, we will denote \(n\)-fold multiples of the trivial representation of \(G\) as just the natural number \(n\), because the unique ring homomorphism \(\mathbb{Z}\to R(G)\) identifies both.
\begin{Def}
    We define a \(\lambda\)-structure on \(R(G)\) via exterior powers
    \[\lambda^i(x)\coloneq\bigwedge_{j=1}^i x \]
    where \(x\) is a representation of \(G\).
    This can be uniquely extended to a map \(R(G)\to R(G)\)
    such that \(\lambda^0(x)=1\) and
    \[\lambda^n(x+y)=\sum_{i=0}^n\lambda^i(x)\lambda^{n-i}(y)\text{ for }x,y\in R(G).\]
    Thus we get so-called \(\gamma\)-operations
    \[\gamma^i(x)\coloneq\lambda^i(x+i-1).\]
\end{Def}

There is a purely axiomatical notion of (augmented) \(\lambda\)-rings that we do not explore;
see for example \cite[Generalities]{Zi10}.
The concept of \(\gamma\)-filtrations can be generalized to this more abstract setting. 
\begin{Def}
    The augmentation ideal \(\mathrm{I}\) of \(R(G)\) is defined to be the kernel of the extended degree map
    \[\mathrm{deg}\colon R(G)\to\mathbb{Z}.\]
\end{Def}
\begin{Def}
    The \(n\)-th \(\gamma\)-ideal \(\Gamma^n\trianglelefteq R(G)\) is defined as the abelian group generated by the finite products \(\prod_i \gamma^{j_i}(x_i)\) with \(x_i\in I\) and \(\sum_i j_i\geq n\).
    The descending chain of \(\gamma\)-ideals defines the \(\gamma\)-filtration on \(R(G)\).
\end{Def}

\begin{Def}
    The associated graded to the \(\gamma\)-filtration is defined as the abelian group
    \[\gr_\gamma^*R(G)=\bigoplus_{i=0}^\infty\Gamma^i/\Gamma^{i+1},\] 
    which comes equipped with a ring structure because \(\Gamma^m\Gamma^n\leq\Gamma^{m+n}\).
    We call the residue class \(\gamma^i(x-\deg(x))+\Gamma^{i+1}\) the \(i\)-th Chern class
    of a representation \(x\). This gives rise to a notion of total Chern classes
    \[c_T(x)\in \gr_{\gamma}^* R(G)[[T]]\] such that 
    \[c_T(x)\coloneq\sum_i c_i(x) T^i.\] 
\end{Def}

We will now define the geometric filtration on \(R(G)\) as defined in \cite[Section 4]{KaMe}.
There is also an earlier equivalent definition in \cite[Chapter 2]{To14}.
\begin{Def}\thlabel{def:geom}
    Let \(X\) be a variety, by which we mean an integral separated scheme of finite type over a base field \(k\). Furthermore, assume \(X\) is smooth. We take the class in \(K_0(X)\) given by a coherent sheaf on \(X\) to be the alternating sum of terms in a finite locally free resolution of the sheaf.
    Define  \(F_{\mathrm{geom}}^iK_0(X)\leq K_0(X)\) to be the subgroup generated by classes of
    coherent sheaves on \(X\) whose support has codimension of at least \(i\).
    We call this the geometric filtration on \(K^0(X)\).
    Take \(U/G\coloneq(V-S)/G\) to be an approximation of \(BG\) as described in \thref{thm:defthm}
    such that \(S\) has codimension at least \(i+1\). By definition and \cite[Theorem 3.1]{toold} there is a restriction map 
    \(\alpha_{U/G}\colon R(G)\to K_0(BG)\to K_0(U/G).\)
    Define \(F_{\mathrm{geom}}^i\leq R(G)\) to be the preimage of \(F_{\mathrm{geom}}^iK^0(U/G)\)
    under \(\alpha_{U/G}\). It is proven in \cite[Section 4]{KaMe} that this is independent of the choice of
    \(U/G\).
    This again gives rise to an associated graded ring \(gr^*_{\mathrm{geom}}R(G)\), whose graded pieces are the \(F_{\mathrm{geom}}^i/F_{\mathrm{geom}}^{i+1}\). 
\end{Def}
\begin{Prop}
    The geometric filtration on \(K_0(BG)\) gives rise to an associated graded \[\gr_{\mathrm{geom}}^* K_0(BG)\]
    which is naturally isomorphic to \(\gr_{\mathrm{geom}}^* R(G)\) via the Atiyah--Segal map
    \(R(G)\to K_0(BG)\) constructed by Totaro.
\end{Prop}
\begin{proof}
    The topologies induced on \(R(G)\) by the geometric filtration and the filtration by powers of the kernel of the extended degree map coincide; see \cite[Corollary 4.8]{KaMe}.
    Thus we can understand \(K_0(BG)\) as the inverse limit over the rings \(R(G)/F_{\mathrm{geom}}^i\).
    We can now define the geometric filtration on \(K_0(BG)\) by seeing that \(F_{\mathrm{geom}}^iK^0(BG)\) is the image of the inverse system \(F_{\mathrm{geom}}^i/F_{\mathrm{geom}}^j\) with
    \(j>i\). We can conclude that \[F_{\mathrm{geom}}^i/F_{\mathrm{geom}}^{i+1}\cong F_{\mathrm{geom}}^iK^0(BG)/F_{\mathrm{geom}}^{i+1}K^0(BG)\]
    by checking the isomorphism on any term in the inverse system
    \[(F_{\mathrm{geom}}^i/F_{\mathrm{geom}}^j)/(F_{\mathrm{geom}}^{i+1}/F_{\mathrm{geom}}^j)\cong F_{\mathrm{geom}}^i/F_{\mathrm{geom}}^{i+1}.\]
\end{proof}
\begin{Prop}\thlabel{Prop:lowfilt}
    \[\Gamma^0=F_{\mathrm{geom}}^0, \Gamma^1=F_{\mathrm{geom}}^1, \Gamma^2=F_{\mathrm{geom}}^2, \Gamma^i\subseteq F_{\mathrm{geom}}^i\text{ for } i>2.\]
    In particular, there is a natural map \(gr^*_\gamma R(G)\to gr^*_{\mathrm{geom}}R(G)\) that is a bijection in degrees 0,1
    and a surjection in degree 2. Furthermore, if the map is a bijection in all degrees up to \(i\), then it is a surjection in degree \(i+1\).
\end{Prop}
\begin{proof}
    See \cite[Corollaries 4.8 and 4.9]{KaMe}.
\end{proof}
Having set up the machinery that makes our computations run, we still need to explain how 
the associated graded to the geometric filtration approximates \(CH^*(BG)\) in low degrees.
\subsection{Motivic Cohomology and the Motivic Atiyah--Hirzebruch Spectral Sequence}\label{sec:mot}

The goal of this section is to state the motivic Atiyah--Hirzebruch spectral sequence and some of its useful properties.
To state the results, we also mention power operations on motivic cohomology.
We will not give the constructions of any of these objects and treat them as black boxes. 
We refer the curious reader to \cite{motcohom} for a thorough treatment of motivic cohomology, to \cite{powop} for a construction of the power operations on it and to \cite{ahss} for a treatment of the motivic Atiyah--Hirzebruch spectral sequence.

This section is based on parts of \cite[Sections 2.10,6.2,6.3,15.4]{To14}. 
We will look at the case where \(X\) is a smooth scheme of finite type over a perfect infinite base field \(k\). The results extend to \(CH^*(BG)\) and \(K_*(BG)\) for \(G\) an affine finite type group scheme over \(k\) via Totaro's approximation in \thref{thm:defthm}.

The \(E_2\)-terms of the motivic Atiyah--Hirzebruch spectral sequence 
\[E_2^{i,j}\coloneq H^i_{\mathrm{mot}}(X,\mathbb{Z}(-j/2))\implies K_{-i-j}(X)\]
are the bigraded motivic cohomology groups introduced in various forms by Bloch, Levine and Voevodsky.
The bidegree \((2i,-2i)\) diagonal of the \(E_2\)-page, i.e., motivic cohomology of bidegree \((2i,i)\),
can be naturally identified with the Chow groups \(CH^i(X)\).
The differentials of the motivic AHSS are of the shape 
\[d_n\colon E_{n}^{i,j}\to E_{n}^{i+n,j-n+1}.\]
This spectral sequence is strongly convergent; see \cite{ahss}.
The filtration induced by this spectral sequence on \(K_0(BG)\) coincides with the coniveau filtration appearing in \thref{def:geom}.

Motivic cohomology comes with a wealth of interesting structures.
One can consider motivic cohomology with coefficients in an abelian group \(A\),
denoted by \(H^{i}_{\mathrm{mot}}(X,A(j))\) such that
\[H^{2i}_{\mathrm{mot}}(X,A(i))\cong CH^i(X)\otimes A.\]
If \(R\) is a ring, then motivic cohomology can also be equipped with a product structure, turning
\[H^{*}_{\mathrm{mot}}(X,R(*))\]
into a bigraded ring that is graded-commutative with respect to the first grading.
Specializing to \(H^{2i}_{\mathrm{mot}}(X,R(i))\), this recovers the product structure on
\(CH^*(X)\otimes R\).

The Beilinson--Lichtenbaum conjecture, which is now a theorem due to Voevodsky, compares motivic cohomology and étale cohomology.
\begin{Thm}
    There exists a cycle class map, which is natural with respect to pullback,
    \[H^{i}_{\mathrm{mot}}(X,\mathbb{Z}/n\mathbb{Z}(j))\to H^{i}_{\mathrm{ét}}(X,\mu_n^{\otimes j})\]
    where \(\mu_n\) is the sheaf of \(n\)-th roots of unity. If \(k=\mathbb{C}\), we can identify
    the right hand term \[H^{i}_{\mathrm{ét}}(X,\mu_n^{\otimes j})\cong H^{i}_{\mathrm{sing}}(X(\mathbb{C}),\mathbb{Z}/n\mathbb{Z})\]
    via the Artin comparison theorem and the case of \(i=2j\) recovers the cycle class map for Chow groups.
\end{Thm}
\begin{proof}
    See \cite[Theorem 10.2]{motcohom}.
\end{proof}
\begin{Thm}[Beilinson--Lichtenbaum Conjecture]
    The cycle class map
    \[H^{i}_{\mathrm{mot}}(X,\mathbb{Z}/n\mathbb{Z}(j))\to H^{i}_{\mathrm{ét}}(X,\mu_n^{\otimes j})\]
    is an isomorphism for \(i\leq j\) and injective for \(i=j+1\).
\end{Thm}
\begin{proof}
    See \cite[Theorem 6.17]{BelLi}.
\end{proof}

We now state two vanishing properties for motivic cohomology that reveal the shape of the Atiyah--Hirzebruch spectral sequence.
\begin{Thm}
    The motivic cohomology group 
    \(H^{i}_{\mathrm{mot}}(X,A(j))\)
    vanishes for \(j<0\) and \(i>2j\).
\end{Thm}
\begin{proof}
    See \cite[Theorem 19.3]{motcohom} for \(i>2j\) and \cite[Definition 3.1]{motcohom} for \(j<0\).
\end{proof}

This tells us that the coordinates of the non-vanishing terms in the motivic Atiyah--Hirzebruch spectral sequence are bounded by the diagonal \(i=2j\) which consists of Chow groups on the \(E_2\)-page
and the graded parts \(gr^i_\mathrm{geom} K_0(X)\) on the \(E_\infty\)-page. In particular, \(gr^i_\mathrm{geom} K_0(X)\) is
a quotient of \(CH^i(X)\). Furthermore, there are no non-vanishing terms above the horizontal line
\(i=0\), meaning only finitely many differentials are hitting \(CH^i(X)\). 

\begin{Thm}\thlabel{thm:surjgrade}
    The motivic Atiyah--Hirzebruch spectral sequence gives rise to natural surjections \(CH^i(BG)\to gr^i_{\mathrm{geom}}R(G)\) that identify Chern classes of representations with their counterparts in the image of \(gr^i_{\gamma}R(G)\to gr^i_{\mathrm{geom}}R(G)\).
    After tensoring with \(\mathbb{Z}_{(p)}\), all maps are isomorphisms in degrees \(i\leq p\).
\end{Thm}
\begin{proof}
    See \cite[Theorem 2.25]{To14}.
\end{proof}
Using power operations on motivic cohomology, we will now state a description of the only non-trivial differential that hits \(CH^{p+1}(X)\) after localizing at the prime ideal \((p)\trianglelefteq \mathbb{Z}\). This is a result due to Yagunov in \cite{diff} with some refinement by Totaro. 
\begin{Def}
    A short exact sequence of abelian groups \(0\to A\to B\to C\to 0\)
     gives rise to a motivic Bockstein via the boundary map
    \[\beta\colon H_{\mathrm{mot}}^i(X,C(j))\to H_{\mathrm{mot}}^{i+1}(X,A(j)).\]
    In the case of the short exact sequence \(\mathbb{Z}/p\mathbb{Z}\to\mathbb{Z}/p^2\mathbb{Z}\to \mathbb{Z}/p\mathbb{Z}\), the Bockstein is a differential in the sense that
    \[\beta(xy)=\beta(x)y+(-1)^ix\beta(y)\]
    for \(x\in H^i_{\mathrm{mot}}(X,\mathbb{Z}/p\mathbb{Z}(j))\).
\end{Def}
\begin{Prop}
    There exist motivic power operations
    \[P^a\colon H_{\mathrm{mot}}^i(X,\mathbb{Z}/p\mathbb{Z}(j))\to H_{\mathrm{mot}}^{i+2a(p-1)}(X,\mathbb{Z}/p\mathbb{Z}(j+(p-1)a))\]
    such that \(P^0\) is the identity; for \(x\in CH^a(X)/p\cong H^{2a}_{\mathrm{mot}}(X,\mathbb{Z}/p\mathbb{Z}(a))\)
    we have \(P^a(x)=x^p,\)
    and  for \(x \in H_{\mathrm{mot}}^i(X,\mathbb{Z}/p\mathbb{Z}(j))\) with \(a>i-j\) and \(a\geq j\)
    we have \(P^a(x)=0.\)
    
    For odd \(p\), there is a Cartan formula
    \[P^n(u\cup v)=\sum_{i=0}^n P^i(u)\cup  P^{n-i}(v).\]
    Suppose \(k=\mathbb{C}\) and denote by \(\tau\in H^0(\mathrm{Spec}(\mathbb{C}),\mathbb{Z}/2\mathbb{Z}(1))\) the non-zero element. For \(p=2\), the motivic power operations fulfill a
    Cartan formula
    \[P^n(u\cup v)=\sum_{i=0}^n P^i(u)\cup  P^{n-i}(v)+\tau\sum_{i=0}^{n-1}\beta P^{i}(u)\cup \beta P^{n-1-i}(v).\] 
\end{Prop}
\begin{proof}
    This has been proven in \cite[Section 9]{powop}.
\end{proof}

We can now state a description of the only non-trivial differential hitting \(CH^{p+1}(X)\).
\begin{Thm}
    Suppose \(k=\mathbb{C}\). After localizing at the prime ideal \((p)\),
    the only non-trivial differential in the motivic AHSS hitting \(CH^{p+1}(X)\) is 
    \[d_{2p-1}\colon H^3_{\mathrm{mot}}(X,\mathbb{Z}(2))\to CH^{p+1}(X).\]
    It can be identified with
    \[\begin{tikzcd}
        H^3_{\mathrm{mot}}(X,\mathbb{Z}(2))\ar[r]&H^3_{\mathrm{mot}}(X,\mathbb{Z}/p\mathbb{Z}(2))\ar[r,"-P^1"]&H_{\mathrm{mot}}^{2p+1}(X,\mathbb{Z}/p\mathbb{Z}(p+1))\ar[r,"\beta"]&CH^{p+1}(X).
    \end{tikzcd}\]
\end{Thm}
\begin{proof}
    Yagunov proves in \cite{diff} that for \(p>2\), \(d_{2p-1}\) is the first non-vanishing differential and that it is of the form \(a\beta P^1\) for some constant \(a\in\mathbb{Z}/p\mathbb{Z}\). Totaro completes the proof in \cite[Lemma 15.11]{To14}.
\end{proof}
Totaro gives the differential above meaning in terms of topological cycles using the Beilinson--Lichtenbaum conjecture. We will state this in the case of classifying spaces of discrete \(p\)-groups:
\begin{Lem}\thlabel{lem:surjgrade3}
    Suppose \(G\) is a discrete \(p\)-group over \(\mathbb{C}\). There exists a natural map 
    \[\beta P^1\colon H_{\mathrm{sing}}^3(BG,\mathbb{Z})\to CH^{p+1}(BG)\]
    whose image coincides with the image of the differential \(d_{2p-1}\) in the motivic Atiyah--Hirzebruch spectral sequence.
    In particular,
    \[CH^{p+1}(BG)/\beta P^1 H_{\mathrm{sing}}^3(BG,\mathbb{Z})\cong gr^{p+1}_{\mathrm{geom}} R(G).\]
\end{Lem}
\begin{proof}
    This is proven in \cite[Lemma 15.11]{To14}. 
\end{proof}

\subsection{Controlling the Chow Ring in High Degree}\label{sec:control}

In \autoref{sec:filter}, we presented the \(\gamma\)- and the geometric filtration on \(R(G)\) which give rise to associated graded algebras that approximate \(CH^*(BG)\)
in low degrees. If \(G\) is a finite discrete group over \(\mathbb{C}\), these low-degree parts of the two associated graded algebras are computable by our code \cite{GGCR}
in many cases. To get the entire mod \(p\) Chow ring, we still have to deal with the high degrees of \(CH^*(BG)/p\). Totaro provides in \cite[Chapter 6]{To14}
and \cite[Chapter 12]{To14} two powerful tools that bound the degrees of computations necessary to
determine \(CH^*(BG)/p\). The bounds roughly scale with the degree of a faithful representation of \(G\), which is why our methods are most fruitful for groups that admit faithful representations of low degree.

We will denote by \(M^{\leq d}\) the quotient of a graded module \(M\) by its elements of degree greater than \(d\). 
\begin{Thm}\thlabel{thm:detect}
    Suppose \(G\) is a finite discrete group over \(\mathbb{C}\), has a faithful representation of degree \(n\) and the center of \(\Syl_p(G)\) is of \(p\)-rank \(c\). For any subgroup \(H\leq G\), denote by \(C_G(H)\) the centralizer of \(H\) in \(G\). The \(\mathbb{F}_p\)-algebra homomorphism
    \[CH^*(BG)/p\to\prod_{V}CH^*(BV)/p\otimes_{\mathbb{F}_p} CH^{\leq (n-c)}(BC_G(V))/p\]
    is injective. Here the component maps are given by the pullback along the multiplication map
    \(V\times C_G(V)\to G\), and \(V\) runs over the set of elementary abelian subgroups of \(G\).
\end{Thm}
\begin{proof}
    This is proven in \cite[Theorem 12.7]{To14}.
\end{proof}

We will use this detection result to check the injectivity of the mod \(p\) cycle class map in high degree.

\begin{Kor}\thlabel{Kor:detect4}
     Suppose \(G\) is a finite discrete group over \(\mathbb{C}\), has a faithful representation of degree \(n\) and the center of \(\Syl_p(G)\) is of \(p\)-rank \(c\). Let \(H_i\leq G\) be a family of subgroups such that
     for every non-central elementary abelian subgroup \(V\leq G\), the centralizer \(C_G(V)\) is a subgroup
     of one of the \(H_i\), and assume that the cycle class maps
     \[CH^*(BH_i)/p\to H^{2*}(BH_i,\mathbb{Z})/p\]
     are injective.
    If furthermore 
     \[CH^i(BG)/p\to H^{2i}(BG,\mathbb{Z})/p\]
     is injective  for \(i\leq n-c\), then it is injective for all \(i\).
\end{Kor}
\begin{proof}
    By \thref{thm:detect}, the map
    \[CH^*(BG)/p\to\prod_{V}CH^*(BV)/p\otimes_{\mathbb{F}_p} CH^{\leq (n-c)}(BC_G(V))/p\]
    is injective and this factors through
    \[CH^*(BG)/p\to \prod_iCH^*(BH_i)/p\times\prod_{V\text{ central}}CH^*(BV)/p\otimes_{\mathbb{F}_p} CH^{\leq (n-c)}(BG)/p\]
    which therefore has to be injective as well.
    By our assumption 
    that \[CH^*(BH_i)/p\to H^{2*}(BH_i,\mathbb{Z})/p\] is always injective,
    we get that 
    \[x\in \mathrm{ker}(CH^*(BG)/p\to  H^{2*}(BG,\mathbb{Z})/p)\]
    is already zero if it restricts to zero under the map
    \[CH^*(BG)/p\to \prod_{V\text{ central}}CH^*(BV)/p\otimes_{\mathbb{F}_p} CH^{\leq (n-c)}(BG)/p.\]

     As \(\mathbb{F}_p\)-algebras are flat and the mod \(p\) cycle class map is injective for elementary abelian groups and for \(G\)
     up to degree \(n-c\), we see that
     \[\prod_{V\text{ central}}CH^*(BV)/p\otimes_{\mathbb{F}_p} CH^{\leq (n-c)}(BG)/p\to \prod_{V\text{ central}}H^{2*}(BV,\mathbb{Z})/p\otimes_{\mathbb{F}_p} H^{\leq 2(n-c)}(BG,\mathbb{Z})/p\]
     is injective. This shows \(x=0\).
\end{proof}

To formulate the second tool, we have to fix some notation. 
\begin{Def}\thlabel{def:sigma}
    Let \(R^*\) be a commutative graded algebra over a field \(k\) with \(R^0\cong k\). Take \(\overline{k}\)
    to be the algebraic closure of \(k\). Define \(\sigma(R^*)\) to be the
    minimum of all the \(\sum_i(|y_i|-1)\) over all homomorphisms
    \[\overline{k}[y_1,\dots, y_n]\to R^*\otimes_k \overline{k}\]
    such that \(R^*\otimes_k \overline{k}\) is generated by elements of bounded
    degree as a module over the polynomial ring \(\overline{k}[y_1,\dots, y_n]\).
    This \(\sigma(R^*)\) does not exist in general.
\end{Def}
Note that it would suffice to replace every instance of \(\overline{k}\) in the above
definition with \(k\) as \(\overline{k}\) is a flat \(k\)-module. This slightly weaker version is how the upcoming \thref{thm:reg} will be used throughout this text.

The following theorem (after modding out \(p\)) gives us an example of a homomorphism \[k[y_1,\dots, y_n]\to R^*\] as in the previous definition.
\begin{Thm}\thlabel{thm:faithgens}
    Suppose \(G\) has a faithful representation \(V\) of degree \(n\). Then \(CH^*(BG)\)
    is generated as a module over the graded polynomial ring \(\mathbb{Z}[c_1(V),\dots, c_n(V)]\) by elements of degrees at most \(n^2\).
\end{Thm}
\begin{proof}
   This has been proven in \cite[Theorem 5.1]{To14}.
\end{proof}

Now we can state the second powerful tool. It gives us even more control in high degrees
compared to \thref{thm:detect}, but the required lower bound on these degrees is usually higher. 
\begin{Thm}\thlabel{thm:reg}
    Let \(G\) be a finite group scheme and \(\mathrm{char}(k)\neq p\). The \(\sigma\coloneqq\sigma(CH^*(BG)/p)\) defined in \thref{def:sigma} exists.
    Take \(y_i\) to be the generators of the polynomial algebra appearing in \thref{def:sigma} such that \(\sigma=\sum_i(|y_i|-1)\).
    The \(\mathbb{F}_p\)-algebra \(CH^*(BG)/p\) is generated by 
    elements of degree at most
    \(\max\{|y_i|,\sigma\}\) modulo relations of degree at most 
    \[\max\{|y_i|, \sigma+1,2\sigma\}.\]
\end{Thm}
\begin{proof}
    This is proven in \cite[Lemma 6.4 and Theorem 6.5]{To14}.
\end{proof}
\thref{thm:reg} can be formulated as a Castelnuovo--Mumford regularity result on \(CH^*(BG)/p\), hence the title of the section. For details, see \cite[Section 6]{To14}.

\section{Generalized Quaternion Groups}\label{sec:quat}

 As an intermediate step towards our main computation, we determine the integral Chow rings of the generalized quaternion groups \(Q_{2^{n+1}}\), extending Totaro's computation of the mod 2 Chow ring in \cite[Lemma 13.1]{To14}. The author treats the more general case of \(Q_{4n}\) in \cite[Proposition 4.3]{zphd}.
As always, we consider finite groups as discrete groups over \(\mathbb{C}\).
We want to determine the integral Chow ring of the quaternion group \[Q_{2^{n+1}}\coloneqq \langle x,y\mid x^{2^n}=y^4=1,yxy^{-1}=x^{-1}, y^2=x^{2^{n-1}}\rangle.\] 
As we will express it in terms of Chern classes, we first fix some notations for representations:
\begin{gather*}
f\colon x\mapsto -1,y\mapsto1\\g\colon x\mapsto 1,y\mapsto -1,
\end{gather*}
for odd \(i\)
\begin{gather*}
W_i\colon x\mapsto\begin{pmatrix}
    \zeta_{2^{n}}^i&0\\0& \zeta_{2^n}^{-i}
\end{pmatrix}, y\mapsto \begin{pmatrix}
    0&1\\-1& 0
\end{pmatrix},
\end{gather*}
and for even \(i\)
\begin{gather*}
W_i\colon x\mapsto\begin{pmatrix}
    \zeta_{2^n}^i&0\\0& \zeta_{2^n}^{-i}
\end{pmatrix}, y\mapsto \begin{pmatrix}
    0&1\\1& 0
\end{pmatrix}.
\end{gather*}
We also denote \(W\coloneq W_1\) and observe that \(W_0=1\oplus g,W_{2^{n-1}}=f\oplus (f\otimes g)\).

\begin{Thm}\thlabel{thm:quatcohom}
    \[H^*(BQ_{8},\mathbb{Z})\cong \frac{\mathbb{Z}[A,B,C]}{(2A, 2B, 8C, A^2, B^2 , AB - 4C)}\]
    and for \(n\geq 3\)
    \[H^*(BQ_{2^{n+1}},\mathbb{Z})\cong \frac{\mathbb{Z}[A,B,C]}{(2A, 2B, 2^{n+1}C, A^2, B^2-2^{n}C , AB-2^{n}C)}\]
    with \(|A|=|B|=2, |C|=4\).
\end{Thm}
\begin{proof}
    The case of \(Q_8\) is due to Atiyah in \cite{Ati61}, and the general case is due to Hayami and Sanada in \cite[Theorem 3]{quat}.
\end{proof}

\begin{Prop}\thlabel{prop:chowq}
    \[CH^*(BQ_{8})\cong \frac{\mathbb{Z}[c_1(f),c_1(g),c_2(W)]}{(2c_1(f), 2c_1(g), 8c_2(W), c_1(f)^2, c_1(g)^2 , c_1(f)c_1(g) - 4c_2(W))}\]
    and for \(n\geq 3\)
    \[CH^*(BQ_{2^{n+1}})\cong \frac{\mathbb{Z}[c_1(f),c_1(g),c_2(W)]}{(2c_1(f), 2c_1(g), 2^{n+1}c_2(W), c_1(g)^2, c_1(f)^2-2^{n}c_2(W) , c_1(f)c_1(g)-c_1(f)^2)}.\]
    Furthermore, \(c_1(W)=0\) and the integral cycle class map is an isomorphism in both cases.
\end{Prop}

\begin{proof}
    We know \(CH^*(BQ_{2^{n+1}})/2\) with \(n\geq 2\) is generated by elements of degree at most 2 modulo relations of degree at most 2 due to 
    \thref{thm:reg}. As the \(CH^i(BQ_{2^{n+1}})\) are all \(2^{n+1}\)-torsion, we get that \(CH^*(BQ_{2^{n+1}})\) is generated by lifts of the mod 2 generators modulo relations
    of degree at most 2 and possibly relations of higher degree that lie in the ideal generated by 2.  

    The isomorphism \[CH^1(BQ_{2^{n+1}})\cong H^2(BQ_{2^{n+1}},\mathbb{Z})\cong\langle c_1(f),c_1(g)\rangle_{\mathbb{Z}/2\mathbb{Z}}\] follows from \thref{prop:deg1}.
    We get for odd \(i\) that \(c_1(W_i)=0\) from the fact that \(\det W_i=1\).  For even \(i\) we get \(c_1(W_i)=c_1(g)\).
    
    We already know that the cycle class map is injective in degree 2 from \thref{prop:deg1}, so to show that it is an isomorphism in degree 2, it suffices to show \(2^{n}c_2(W)=c_1(f)c_1(g)\). This then implies that the cycle class map is an isomorphism in all degrees as the target
    is generated by elements of degree at most 2 modulo relations of degree at most 2.

    The universal polynomial for the second Chern class of \(g\otimes W=W\) implies that \(c_1(g)^2\) vanishes.
    This also means that \(c_1(W_{i-1})c_1(W_{i+1})=c_1(g)^2=0\), which we need in a bit.

    The universal polynomial for the second Chern class of the tensor product \[W\otimes W_{i}=W_{i+1}\oplus W_{i-1} \]
    tells us \[2c_2(W)+2c_2(W_i)=c_2(W_{i-1})+c_1(W_{i-1})c_1(W_{i+1})+c_2(W_{i+1}).\] 
    Using the vanishing of \(c_1(W_{i-1})c_1(W_{i+1})\), induction over \(i>0\) gives us \(c_2(W_i)=i^2c_2(W)\).
    The case \(i=0\) follows from \(W_0=1\oplus g\).

    For the case \(n\geq 3\), we use the universal polynomial for the second Chern class of \[f\otimes W=W_{1+2^{n-1}}\] to get 
    \[c_2(W)+c_1(f)^2=c_2(W_{1+2^{n-1}})=(1+2^n+2^{2(n-1)})c_2(W).\]
    Using the fact that \(CH^2(BQ_{2^{n+1}})\) is \(2^{n+1}\)-torsion and by assumption \(n+1\leq 2(n-1)\), we get
    \(2^{n}c_2(W)=c_1(f)^2\). Furthermore, \(W_{2^{n-1}}=f\oplus (f\otimes g)\) implies 
    \[c_1(f)^2+c_1(f)c_1(g)=2^{2(n-1)}c_2(W)=0.\]
    For the case \(n=2\), we use \[c_1(f)^2+c_1(f)c_1(g)=2^{2(n-1)}c_2(W)=4c_2(W)\] and 
    \[c_2(W)+c_1(f)^2=c_2(W_{3})=9c_2(W)=c_2(W)\]
    to show the remaining relations.

    Using the degree 2 relations we see that the cycle class map has to be an isomorphism in degree 2. By the presentation of 
    the integral cohomology rings from \thref{thm:quatcohom}, the cycle class map has to be an isomorphism and we have determined all generators and relations.

\end{proof}

\section{The Main Computation}\label{sec:main}
  In this section we compute \(CH^*(BG)/2\) for the finite group \(G\) of order 32 and index \#44
  in the Small Groups library \cite{SmallGrp}, interpreted as a finite discrete group over \(\mathbb{C}\). This Chow ring will not be generated by Chern classes. The group \(G\) can be finitely presented as
 \[G\coloneq\langle u,v,w\mid u^2,v^4,w^2,[v,w],[u,w]=v^2,[u,v]^2=v^2\rangle.\] 
 We will see that in this case the \(\gamma\)-
 and the geometric filtration do not coincide, and thus there are generators that cannot be expressed in terms of Chern classes.

Our plan of attack is:
\begin{itemize}
    \item Determine \(R(G)\) including its \(\lambda\)-structure and restrictions to the groups mentioned below.
    \item Compute for \(i=1,2,3\) \(\gr^i_{\gamma} R(G)\), and from this, \(\gr^i_{\mathrm{geom}} R(G)\) by restriction and transfer arguments.
    \item Determine \(CH^i(BG)\) for \(i=1,2,3\) via \thref{thm:surjgrade} and \thref{lem:surjgrade3} from \(\gr^i_{\mathrm{geom}} R(G)\). We will see that in these degrees the combined restriction map to the subgroups below is injective both integrally and modulo 2.
    \item  By \thref{Kor:detect4} the cycle class map modulo 2 will be injective.
    \item The kernel of the combined (integral) restriction map to some subgroups gives a list of possible relations, and we show that all vanish by comparing to the group cohomology of \(G\). By the same strategy we 
    show that we found all generators up to degree 6, and beyond that we use \thref{thm:reg}.
\end{itemize}
We will use restriction methods and we will restrict to the following subgroups:
\begin{itemize}
    \item Take \(\mathrm{Ab}_1^{2,4}\cong C_2\times C_4\) to be the subgroup generated by
    \(u,w[v^3,u]\) where \(u\) generates \(C_2\times 1\) and \(w[v^3,u]\) generates \(1\times C_4\).
    \item Take \(\mathrm{Ab}_2^{2,4}\cong C_2\times C_4\) to be the subgroup generated by
    \(w,[v^3,u]\) where \(w\) generates \(C_2\times 1\) and \([v^3,u]\) generates \(1\times C_4\).
    \item Take \(\mathrm{Ab}_3^{2,4}\cong C_2\times C_4\) to be the subgroup generated by
    \(u[v^3,u],w[v^3,u]\) where \(u[v^3,u]\) generates \(C_2\times 1\) and \(w[v^3,u]\) generates \(1\times C_4\).
    \item Take \(\mathrm{Ab}^{8}\cong C_8\) to be the subgroup generated by
    \(uv\).
    \item Take \(M_1\cong Q_{16}\) to be the subgroup generated by
    \(x\coloneq uwv,y\coloneq v\). These generators fit the presentation given in \autoref{sec:quat},
    meaning \(x^8=1, y^2=x^4, yxy^{-1}=x^{-1}\).
    \item Take \(M_2\cong Q_{8}\times C_2\) to be the subgroup generated by
    \(x\coloneq [v^3,u],y\coloneq v,z\coloneq v^2w\). Here \(x,y\) generate \(Q_8\times 1\) fitting the presentation given in \autoref{sec:quat},
    i.e., \(x^4=1, y^2=x^2,yxy^{-1}=x^{-1} \). Also \(z\) generates \(1\times C_2\).
\end{itemize}
Note that the centralizers of all non-central cyclic elementary abelian subgroups of \(G\) are 
\begin{gather*}C_G(\langle u[v^3,u]\rangle)=C_G(\langle u[v^3,u]v^2\rangle)=\mathrm{Ab}_3^{2,4},\\C_G(\langle u\rangle)=C_G(\langle uv^2\rangle)=\mathrm{Ab}_1^{2,4},\\C_G(\langle w\rangle)=C_G(\langle wv^2\rangle)=M_2\end{gather*}
as determined using \cite{GAP4}.
This means, by \thref{lem:elab} and \thref{prop:chowq}, that we only need to show that the mod 2 cycle class map for \(G\) is injective up to degree 3 to get that it is injective in all degrees; see \thref{Kor:detect4}. As \(\mathrm{Ab}_1^{2,4},\mathrm{Ab}_3^{2,4}\) are conjugate, we can even ignore the restriction to \(\mathrm{Ab}_3^{2,4}\), because the conjugation action of a group
on the Chow ring of its classifying space is always trivial.
\subsection{Representations of \texttt{SmallGroup(32,44)}}\label{sec:rep}
The following proposition is simply taken from the character tables provided by \cite{GAP4}. Its counterpart
\cite[Proposition 4.4]{zphd} incorrectly states \(\lambda^2(\eta)=1+b+c+abc+\rho\). As explained in the introduction,
we have corrected the few steps involving this term and the resulting computation is only marginally different from 
its counterpart in \cite[Chapter 4]{zphd}. 
\begin{Prop}\thlabel{prop:repg}
    The representation ring \(R(G)\) is given by
    \begin{equation*}
        \frac{\mathbb{Z}[a, b,c, \rho,\eta]}{\left(\substack{a^2=b^2=c^2=1,a\rho=b\rho=\rho,\rho^2=1+a+b+ab,\rho\eta=2\eta,
        \\a\eta=b\eta=c\eta=\eta\\\eta^2=1+a+b+ab+c+ac+bc+abc+2\rho+2c\rho}\right)}
    \end{equation*}
    where we denote
    \begin{gather*}
        a\colon u\mapsto -1, v\mapsto -1, w\mapsto 1\\
        b\colon u\mapsto -1, v\mapsto 1, w\mapsto 1\\
        c\colon u\mapsto -1, v\mapsto 1, w\mapsto -1\\
    \end{gather*}
    and
    \[\rho\colon u\mapsto\begin{pmatrix}0&1\\1&0\end{pmatrix},v\mapsto\begin{pmatrix}1&0\\0&-1\end{pmatrix},w\mapsto\begin{pmatrix}1&0\\0&1\end{pmatrix}\]
    and
    \[\eta\colon u\to \begin{pmatrix}
        0&0&0&1\\0&1&0&0\\
        0&0&-1& 0\\
        1&0&0&0
    \end{pmatrix}, v\mapsto\begin{pmatrix}
        0&1&0&0\\-1&0&0&0\\
        0&0&0& -1\\
        0&0&1&0
    \end{pmatrix}, w\mapsto\begin{pmatrix}
        0&0&0&-i\\0&0&-i&0\\
        0&i&0&0\\
        i&0&0&0
    \end{pmatrix}.\]
    In particular, there are eight irreducible representations of degree 1, two of degree 2 and one of degree 4.
    Furthermore, we have exterior powers
    \begin{equation*}
    \lambda^2(\rho)=a,\lambda^2(\eta)=1+b+c+abc+c\rho,\lambda^3(\eta)=\eta,\lambda^4(\eta)=1.
    \end{equation*}
\end{Prop}

\subsection{Determining Degree 1}\label{sec:deg1}
\begin{Lem}\thlabel{lem:deg1}
    \begin{align*}
        \gr_\gamma^1R(G)\cong \gr_{\mathrm{geom}}^1R(G)\cong CH^1(BG)\cong\langle c_1(b),c_1(c),c_1(\rho)\rangle_{\mathbb{Z}/2\mathbb{Z}}
    \end{align*}
    and \(c_1(\eta)=0\).
\end{Lem}
\begin{proof}
    By \thref{prop:deg1} \[CH^1(BG)\cong \mathrm{Hom}(G,\mathbb{C}^\times)=\langle a, b, c\rangle_{\mathbb{Z}/2\mathbb{Z}}.\]
    Because \(\lambda^2(\rho)=a,\lambda^4(\eta)=1\), we get the desired statement.
\end{proof}
\subsection{Determining Degree 2}\label{sec:deg2}
The following lemma is a fixed version of
\cite[Lemma 4.6]{zphd}, which incorrectly states \[c_2(\rho)=c_1(\rho)^2+c_1(c)^2+c_1(\rho)c_1(c)+c_1(b)c_1(c)+2c_2(\eta).\]
\begin{Lem}\thlabel{lem:deg2}
    \begin{align*}
        \gr_\gamma^2R(G)&\cong \frac{\langle c_1(\rho)^2,c_1(b)^2, c_1(\rho)c_1(c),c_1(b)c_1(c),c_1(c)^2,c_2(\eta) \rangle_{\mathbb{Z}/8\mathbb{Z}}}
    {\langle 2c_1(\rho)^2,2c_1(b)^2,2c_1(\rho)c_1(c),2c_1(b)c_1(c),2c_1(c)^2\rangle_{\mathbb{Z}/4\mathbb{Z}}}\\
    &\cong (\mathbb{Z}/8\mathbb{Z})\oplus (\mathbb{Z}/2\mathbb{Z})^5
    \end{align*}
    where we can express the terms \(c_1(\rho)c_1(b),c_2(\rho)\) via relations
    \begin{gather*}
        c_1(\rho)c_1(b)=c_1(b)^2,\\
        c_2(\rho)=c_1(\rho)^2+c_1(b)c_1(c)+2c_2(\eta).
    \end{gather*}
\end{Lem}
\begin{proof}
    After applying \thref{lem:deg1}, we know that \(\gr_\gamma^2R(G)\) is generated by the terms
    \[c_1(\rho)^2,c_1(\rho)c_1(b),c_1(b)^2, c_1(\rho)c_1(c),c_1(b)c_1(c),c_1(c)^2,c_2(\rho),c_2(\eta).\]
    Thus we only need to show that \(c_2(\eta)\) is 8-torsion,
    that the relations
        \begin{gather*}
        c_1(\rho)c_1(b)=c_1(b)^2,\\
        c_2(\rho)=c_1(\rho)^2+c_1(b)c_1(c)+2c_2(\eta)
    \end{gather*}
    hold, and we need to convince ourselves that there are no further relations. Throughout the proof we will use the facts \(c_1(\rho)=c_1(a),c_1(\eta)=0\) to reduce terms.

    We begin with the relation given by the universal polynomial determining the second Chern class of the tensor
    product \(b\otimes\rho=\rho\), which yields \(c_1(\rho)c_1(b)=c_1(b)^2\).
    
    We continue with the relation stemming from the universal polynomial for the second Chern class of the tensor product \(\rho^2=1+a+b+ab\),
    which tells us
    \[c_1(\rho)^2=c_1(\rho)^2+c_1(\rho)c_1(b)+c_1(b)^2=c_2(\rho^2)=4c_2(\rho)+5c_1(\rho)^2=4c_2(\rho)+c_1(\rho)^2.\]
    This means \(c_2(\rho)\) is 4-torsion.
    
    We know \(\lambda^2(\eta)=1+b+c+abc+c\rho\), and the universal polynomial for the second Chern class of a second exterior power together with the fact \(c_1(\eta)=0\) tells us that 
    \[c_2(\lambda^2(\eta))=3c_1(\eta)^2+2c_2(\eta)=2c_2(\eta)\]
    while the Whitney sum formula gives us 
    \begin{align*}c_2(1+b+c+abc+c\rho)=&c_1(\rho)^2+c_1(b)^2+c_1(c)^2\\&+c_1(\rho)c_1(b)+c_1(\rho)c_1(c)+c_1(b)c_1(c)+c_2(c\rho).\end{align*}
    This lets us eliminate the generator \(c_2(\rho)=c_2(c\rho)+c_1(\rho)c_1(c)+c_1(c)^2\) via the relation
    \[c_2(\rho)=c_1(\rho)^2+c_1(b)c_1(c)+2c_2(\eta).\]
    If we plug into this the previous relation
    \[4c_2(\rho)=0\]
    we get
    \[8c_2(\eta)=4c_2(\rho)=0.\]
    
    It remains to show that we have found all relations.
    For this we restrict to the subgroups \(\mathrm{Ab}^{2,4}_1, M_1,M_2\).
    The kernel of the restriction \[\frac{\langle c_1(\rho)^2,c_1(b)^2, c_1(\rho)c_1(c),c_1(b)c_1(c),c_1(c)^2,c_2(\eta) \rangle_{\mathbb{Z}/8\mathbb{Z}}}
    {\langle 2c_1(\rho)^2,2c_1(b)^2,2c_1(\rho)c_1(c),2c_1(b)c_1(c),2c_1(c)^2\rangle_{\mathbb{Z}/4\mathbb{Z}}}\to \prod_{M\in\{\mathrm{Ab}^{2,4}_1, M_1,M_2\}}CH^2(BM)\]
    consists of the subgroup generated by the terms \(c_1(b)c_1(c)+c_1(\rho)^2,c_1(\rho)^2+c_1(b)^2+4c_2(\eta)\).
    To show that no element of \[\langle c_1(b)c_1(c)+c_1(\rho)^2,c_1(\rho)^2+c_1(b)^2+4c_2(\eta)\rangle_{\mathbb{Z}/2\mathbb{Z}}\]
    vanishes in \(\gr^2_\gamma R(G)\), one only has to show that for \(z_1,z_2\in \{0,1\}\)
    \begin{gather*}
        z_1(\gamma^1(b-1)\gamma^1(c-1)+\gamma^1(\rho-2)^2)+z_2(\gamma^1(\rho-2)^2+\gamma^1(b-1)^2+4\gamma^2(\eta-4))\in \Gamma^3\\\implies z_1=z_2=0.
    \end{gather*}
    One can determine a finite generating set of \(\Gamma^3\) as an ideal of \(R(G)\) (see \cite[Proposition 2.19]{zphd})
    and the statement above boils down to a tedious computation with a Gröbner basis. We did not perform this computation
    by hand but used \cite{GGCR} instead. The computation revealed that no non-zero element of 
    \[\langle c_1(b)c_1(c)+c_1(\rho)^2,c_1(\rho)^2+c_1(b)^2+4c_2(\eta)\rangle_{\mathbb{Z}/2\mathbb{Z}}\] 
    vanishes in \(\gr^2_\gamma R(G)\). We invite the curious reader to check this for themselves.
\end{proof}

Define \(H\leq G\) as the subgroup generated by \(x\coloneqq u, y\coloneqq uw,z\coloneqq uwvuv^{-1}\).
This group is finitely presented as \[H=\langle x,y,z\mid x^2=y^2=z^4=1,[x,y]=z^2,[x,z]=[y,z]=1\rangle\]
and it can be identified with the group of order 16 and index 13 in the SmallGroups library. 
We index our character table by the conjugacy classes\[([1_H], [x],[y],[z],[z^2],[xy],[xz],[yz],[z^3],[xyz])\]
and take the following characters from \cite{GAP4}
    \begin{alignat*}{22}
    s&\coloneq(&1&,& -1&,& 1&,& -1&,& 1&,& -1&,& 1&,& -1&,& -1&,& 1&)&,\\
    t&\coloneq(& 1&,& 1&,& -1&,& -1&,& 1&,& -1&,& -1&,& 1&,& -1&,& 1 &)&,\\
    \det U&\coloneq(& 1&,& -1&,& -1&,& -1&,& 1&,& 1&,& 1&,& 1&,& -1&,& -1 &)&,\\
    U&\coloneq(&  2&,& 0&,& 0&,& 2\zeta_4&,& -2&,& 0&,& 0&,& 0&,& -2\zeta_4&,& 0 &).
    \end{alignat*}
The author has computed \(CH^*(BH)\) in \cite[Proposition 5.5]{zphd}, but we will only use this computation to motivate one transfer in the upcoming lemma.

Recall the representations \(f,g,W\) of \(Q_8\) defined in \autoref{sec:quat}.
We also let \(f,g,W\) denote, by abuse of notation, the pullbacks of the corresponding representations of \(Q_8\) along the projection \( Q_8\times C_2\cong M_2\to Q_8\). This notation is only used in the scope of the upcoming lemma, where
it is clear what we mean.

\begin{Lem}\thlabel{lem:transfer}
Taking transfers at the level of \(\gr_\mathrm{geom}^3\), one has
\begin{align*}
    \mathrm{tr}_{M_2}^G(-3(c_2(W)c_1(fg)))= & (\gamma^1(a-1)^2+\gamma^1(b-1)^2+4\gamma^2(\eta-4)+F^4_\mathrm{geom})\\&+c_1(b)^3+c_1(c)^3+c_1(abc)^3+c_1(ab)^3\\
    \mathrm{tr}_H^G(-3(c_2(U)(c_1(s)+c_1(t)+c_1(U))\:+&\:c_1(s)c_1(t)(c_1(U)+c_1(s))))=\\
    &(\gamma^1(b-1)\gamma^1(c-1)+\gamma^1(b-1)^2+4\gamma^2(\eta-4)+F^4_\mathrm{geom})\\&+c_1(a)c_1(c)^2.
\end{align*}
In particular, the terms \begin{gather*}
         c_1(a)^2+c_1(b)^2+4c_2(\eta),\\c_1(b)c_1(c)+c_1(b)^2+4c_2(\eta)
    \end{gather*}
    vanish in \(\gr^2_\mathrm{geom}R(G)\). Note that we may replace \(c_1(a)=c_1(\rho)\) in these terms.
\end{Lem}
\begin{proof}
First we compute the transfer coming from \(M_2\).
We expand the expressions on both sides by terms which vanish in \(\gr^2_\mathrm{geom}\) and then take the transfer of representations
\begin{align*}
\mathrm{tr}_{M_2}^G(-3(\gamma^2(W-2)&\gamma^1(fg-1)-\gamma^2(W-2)^2))=-3\mathrm{tr}_{M_2}^G(fg-f-g+4W-7)\\
=&21+3a+3ab+21b-12\eta.\\
=&\gamma^1(a-1)^2+\gamma^1(b-1)^2+4\gamma^2(\eta-4) \:(\in F^3_\mathrm{geom}\setminus \Gamma^3)\\&+\gamma^1(a-1)^2\gamma^1(b-1)-\gamma^1(c-1)^3-\gamma^1(abc-1)^3+\gamma^1(ab-1)^3\:(\in \Gamma^3)\\&+\gamma^2(c\rho-2)^2+\gamma^1(b-1)^5\:(\in \Gamma^4).
\end{align*}
By itself, this step seems unmotivated, but the idea here is to use the relation \(c_1(f)c_1(g)=4c_2(W)\) in \(gr^2_\gamma R(M_2)\cong CH^2(BM_2)\) coming from the identity \[\gamma^1(f-1)\gamma^1(g-1)-4\gamma^2(W-2)=\gamma^2(W-2)\gamma^1(fg-1)-\gamma^2(W-2)^2.\] To get the identification in the lemma, we just apply the known relations from degrees 1 and 2.

Next we compute the transfer coming from \(H\).
We expand the expression on both sides by terms that vanish; in particular, we use the relation given by the transfer from \(M_2\) above to get
\begin{align*}
\mathrm{tr}_H^G(-3(&\gamma^2(U-2)(\gamma^1(s-1)+ \gamma^1(t-1)+\gamma^1(U-2))\\&+\gamma^1(s-1)\gamma^1(t-1)(\gamma^1(\det U-1)-\gamma^1(s-1))))\\=
&-3\mathrm{tr}_H^G(st-s-t+5U-sU-4\det U-3)\\
=&3\rho-3c\rho+3ac+3bc+9+9ab+12c+12abc-12\eta\\
=&\gamma^1(b-1)^2+\gamma^1(b-1)\gamma^1(c-1)+4\gamma^2(\eta-4)\\&-\gamma^1(b-1)\gamma^1(c-1)^2+\gamma^1(ac-1)^3-\gamma^1(c-1)^3+\gamma^1(a-1)^3+7\gamma^2(\rho-2)\gamma^1(c-1)\\&+\gamma^2(\rho-2)^2+\gamma^1(a-1)^4\gamma^1(c-1)-\gamma^1(ab-1)^4-\gamma^1(abc-1)^4+\gamma^1(c-1)^4.
\end{align*}
This computation step is motivated by the relation \(c_1(s)c_1(t)=4c_2(U)\) in \(gr^2_\gamma R(H)\cong CH^2(BH)\); see \cite[Proposition 5.5]{zphd}.

\end{proof}
\begin{Lem}\thlabel{lem:deg2geom}
        \begin{align*}
        CH^2(BG)\cong \gr_{\mathrm{geom}}^2R(G)&\cong \frac{\langle c_1(\rho)^2, c_1(\rho)c_1(c),c_1(c)^2,c_2(\eta) \rangle_{\mathbb{Z}/8\mathbb{Z}}}
    {\langle 2c_1(\rho)^2,2c_1(\rho)c_1(c),2c_1(c)^2\rangle_{\mathbb{Z}/8\mathbb{Z}}}\\
    &\cong (\mathbb{Z}/8\mathbb{Z})\oplus (\mathbb{Z}/2\mathbb{Z})^3
    \end{align*}
        where we can express the terms \(c_1(b)^2,c_1(\rho)c_1(b),c_1(b)c_1(c),c_2(\rho)\) via relations
    \begin{gather*}
        c_1(\rho)c_1(b)=c_1(b)^2,\\
        c_2(\rho)=c_1(\rho)^2+c_1(b)c_1(c)+2c_2(\eta),\\
        c_1(b)c_1(c)+c_1(\rho)^2=0,\\c_1(\rho)^2+c_1(b)^2+4c_2(\eta)=0.
    \end{gather*}

\end{Lem}
\begin{proof}
    We know \(\gr_{\mathrm{geom}}^2R(G)\cong CH^2(BG)\) is a quotient of \(\gr_{\gamma}^2R(G)\) by \thref{thm:surjgrade}, and
    in the proof of \thref{lem:deg2} we have seen by restriction to \(\mathrm{Ab}^{2,4}_1, M_1,M_2\)
    that the only terms that can lie in the kernel of the map \(\gr_{\gamma}^2R(G)\to \gr_{\mathrm{geom}}^2R(G)\)
    are the elements of the group
    \[\langle c_1(b)c_1(c)+c_1(\rho)^2,c_1(\rho)^2+c_1(b)^2+4c_2(\eta)\rangle_{\mathbb{Z}/2\mathbb{Z}}\leq \gr_{\gamma}^2R(G)\]
    as for these subgroups the \(\gamma\)- and geometric filtration have to coincide.
    In fact, they do lie in the kernel by \thref{lem:transfer}.
\end{proof}
\subsection{Degree 3 of the Associated Graded}\label{sec:assoc3}
The lemmas above reveal that \(F^3_\mathrm{geom}\) is in fact larger than \(\Gamma^3\), meaning \(\gr^3_\mathrm{geom} R(G)\), and thus also \(CH^3(BG)\) are not generated by Chern classes. This makes our computation more difficult. 

Before continuing we will fix some notation. Take \(C_i\) to be a cyclic group of order \(i\) generated by \(x\in C_i\).
Denote by \(\sigma_i\colon C_i\to\mathbb{C}^*\) the map \(x\mapsto \zeta_i\). Denote by \(f_{2^{n+1}},g_{2^{n+1}}, W_{i,2^{n+1}}\)
the representations \(f,g,W_i\) of \(Q_{2^{n+1}}\). For a direct product \(G_1\times G_2\) and representations
\(\alpha\colon G_1\to\GL(n,\mathbb{C}),\beta\colon G_2\to \mathbb{C}^*\), we
denote by \(\alpha\times\beta\colon G_1\times G_2\to\GL(n,\mathbb{C})\) the map 
\((x,y)\mapsto \alpha(x)\beta(y)\) given by scalar multiplication of matrices.

As we have seen in the previous section, in particular in \thref{lem:transfer},
the generators that are not Chern classes come from lifting the classes 
\begin{align*}
    X\coloneqq &\mathrm{tr}_H^G(-3(c_2(U)(c_1(s)+c_1(t)+c_1(U))+c_1(s)c_1(t)(c_1(U)+c_1(s))))\\
    &-\mathrm{tr}_{M_2}^G(-3(c_2(W)c_1(fg)))\\
    &+c_1(c)^3+c_1(abc)^3+c_1(a)c_1(c)^2\\
    =&\gamma^1(a-1)^2+\gamma^1(b-1)\gamma^1(c-1)+F_\mathrm{geom}^4\\    
    Y\coloneqq & \mathrm{tr}_{M_2}^G(-3c_2(W)c_1(fg))+ c_1(c)^3+c_1(abc)^3+c_1(a)^3+c_1(a)c_1(c)^2\\
    =&\gamma^1(a-1)^2+\gamma^1(b-1)^2+4\gamma^2(\eta-4)+F_\mathrm{geom}^4+c_1(a)c_1(c)^2,\\
\end{align*}
along the natural surjection \(CH^3(BG)\to \gr^3_\mathrm{geom} R(G)\). The observant reader will realize that the terms for
\(X, Y\) are not quite the terms appearing in \thref{lem:transfer}. We chose these generators instead to ensure compatibility with the computations in \cite[Chapter 4]{zphd}.

For our restriction methods to work, we need to express how these new generators restrict to subgroups. We will even determine the restriction at the level of \(CH^3\) which gives us the restriction on \(\gr_\mathrm{geom}^3\) for free.

\begin{Lem}\thlabel{lem:restrict2}
We can lift \(X,Y\) to \(\hat{X},\hat{Y}\in CH^3(BG)\) along the map \(CH^3(BG)\to \gr^3_{\mathrm{geom}}R(G)\)
described in \thref{thm:surjgrade} such that the restriction maps of Chow rings are of the form
\begin{itemize}
\item along \(\mathrm{Ab}_1^{2,4}\to G\) \[\hat{X}\mapsto c_1(\sigma_2\times 1)c_1(1\times\sigma_4)^2+c_1(\sigma_2\times 1)^2c_1(1\times\sigma_4)+c_1(\sigma_2\times1)^3, \hat{Y}\mapsto c_1(\sigma_2\times 1)^3,\]
\item along \(\mathrm{Ab}_2^{2,4}\to G\) 
\[\hat{X}\mapsto 0, \hat{Y}\mapsto 0,\]
\item along \(\mathrm{Ab}^{8}\to G\) 
 \[\hat{X}\mapsto 0,\hat{Y}\mapsto 4c_1(\sigma_8)^3,\]
\item along \(M_1\to G\) 
 \[\hat{X}\mapsto c_1(g_{16})c_2(W_{1,16}),\hat{Y}\mapsto c_1(f_{16})c_2(W_{1,16})+c_1(g_{16})c_2(W_{1,16}),\]
\item along \(M_2\to G\) 
 \[\hat{X}\mapsto (c_1(g_8)c_2(W_{1,8})\otimes 1)+(c_1(f_8)\otimes c_1(\sigma_2)^2), \hat{Y}\mapsto (c_1(g_8)c_2(W_{1,8})\otimes 1)+(c_1(f_8)\otimes c_1(\sigma_2)^2).\]

\end{itemize}
\end{Lem}
\begin{proof}
Recall that by \thref{thm:surjgrade} the map \(CH^3(BG)\to \gr^3_{\mathrm{geom}}R(G)\) is surjective
so there exist lifts \(\hat{X},\hat{Y}\in CH^3(BG)\); however we still need to check that they can be assumed to restrict as above. 
It is straightforward to compute the restriction for any of the relevant subgroups \(M\leq G\) on the level of \(\gr_\gamma^*\). 
For \(M\neq M_2\), we do this
by taking lifts of \(\mathrm{res}^G_MX,\mathrm{res}^G_{M}Y\) along \(CH^3(BM)\to \gr^3_{\mathrm{geom}}R(M)\) and using the fact that
the diagram
\[\begin{tikzcd}
    CH^3(BG)\ar[r]\ar[d]& \gr^3_{\mathrm{geom}}R(G)\ar[d]\\
    CH^3(BM)\ar[r]& \gr^3_{\mathrm{geom}}R(M)
\end{tikzcd}\]
is commutative.
Determining such lifts along \(CH^3(BM)\to \gr^3_{\mathrm{geom}}R(M)\) is straightforward 
because for the given \(M\) we have that \(\gr^*_{\mathrm{geom}}R(M)\) is generated by Chern classes
and we can always lift \(\gamma^n(X-\deg X)\in \gr^*_{\mathrm{geom}}R(M)\) to the corresponding Chern class
\(c_n(X)\in CH^*(BM)\). These lifts are in general non-unique and depend on how we present a given element in \(\gr^*_{\mathrm{geom}}R(M)\) in terms of Chern classes, but we will see in a bit that the lifts are unique for \(M\neq M_2\).
For the remaining case of \(M_2\) we use the description of \(\hat X, \hat Y\) via transfers together with the double coset formula; see \cite[Lemma 2.15]{To14}.

We know \(X=\gamma^1(a-1)^2+\gamma^1(b-1)\gamma^1(c-1)\) restricts to \(\mathrm{Ab}_1^{2,4}\)
as\begin{align*}\mathrm{res}^G_{\mathrm{Ab}_1^{2,4}}X=&\gamma^1(\sigma_2\times1-1)^2+\gamma^1(\sigma_2\times 1-1)\gamma^1(\sigma_2\times\sigma_4^2-1)\\=&\gamma^1(\sigma_2\times 1-1)\gamma^1(1\times \sigma_4-1)^2\\&-\gamma^1(\sigma_2\times 1-1)^2\gamma^1(1\times \sigma_4-1)-\gamma^1(\sigma_2\times 1-1)^2\gamma^1(\sigma_2\times\sigma_4^2-1). \end{align*}
Comparing the computation of \(\gr^*_{\gamma}R(C_2\times C_4)\cong \gr^*_{\mathrm{geom}}R(C_2\times C_4)\) due to Chétard in \cite[Proposition 7.1]{Ch20} with \thref{lem:elab},
we see \(CH^3(B(C_2\times C_4))\cong \gr^3_{\mathrm{geom}}R(C_2\times C_4)\).
Thus \(\mathrm{res}^G_{\mathrm{Ab}_1^{2,4}}(X)\) lifts (uniquely) along the map \(CH^3(B\mathrm{Ab}_1^{2,4})\to \gr^3_{\mathrm{geom}}R(\mathrm{Ab}_1^{2,4})\) to \[\mathrm{res}^G_{\mathrm{Ab}_1^{2,4}}\hat{X}=c_1(\sigma_2\times1)c_1(1\times \sigma_4)^2-c_1(\sigma_2\times 1)^2c_1(1\times\sigma_4)-c_1(\sigma_2\times 1)^2c_1(\sigma_2\times \sigma_4^2).\]
We apply the Künneth formula in \thref{lem:elab} to identify the term above with \[\mathrm{res}^G_{\mathrm{Ab}_1^{2,4}}\hat{X}=(c_1(\sigma_2)\otimes c_1(\sigma_4)^2)+(c_1(\sigma_2)^2\otimes c_1(\sigma_4))+(c_1(\sigma_2)^3\otimes 1).\]

We know \(Y=\gamma^1(a-1)^2+\gamma^1(b-1)^2+4\gamma^2(\eta-4)\) restricts to \(\mathrm{Ab}_1^{2,4}\) as
\[\mathrm{res}^G_{\mathrm{Ab}_1^{2,4}}Y=2\gamma^1(\sigma_2\times 1-1)^2+4\gamma^2((1\times\sigma_4)+(1\times \sigma_4^3)+(\sigma_2\times \sigma_4)+(\sigma_2\times \sigma_4^3)-4)\] which can be checked to equal
\begin{gather*}12\gamma^1(\sigma_2\times 1-1)\gamma^1(1\times \sigma_4-1)\gamma^1(1\times \sigma_4^3-1)+6\gamma^1(1\times \sigma_4-1)^4\\
-9\gamma^1(1\times \sigma_4^2-1)^3-5\gamma^1(\sigma_2\times 1 -1)^3-\gamma^1(\sigma_2\times \sigma_4^2-1)^4.\end{gather*}
After applying the Künneth formula in \thref{lem:elab}, this tells us that \(\hat{Y}\) restricts to \[\mathrm{res}^G_{\mathrm{Ab}_1^{2,4}}\hat{Y}=c_1(\sigma_2\times 1)^3\] which is the unique lift of \(\mathrm{res}^G_{\mathrm{Ab}_1^{2,4}}Y\) along  \(CH^3(B\mathrm{Ab}_1^{2,4})\cong \gr^3_{\mathrm{geom}}R(\mathrm{Ab}_1^{2,4})\).

We see that \(X\) restricts to \(\mathrm{Ab}_2^{2,4}\) as \(0\in \gr^3_{\mathrm{geom}}R(\mathrm{Ab}_2^{2,4})\)  which lifts uniquely to \(0\in CH^3(B\mathrm{Ab}_2^{2,4})\). Thus \(\hat{X}\) restricts to 
\(0\in CH^3(B\mathrm{Ab}_2^{2,4})\).

We know \(Y\) restricts to \(\mathrm{Ab}_2^{2,4}\) as \[\mathrm{res}^G_{\mathrm{Ab}_2^{2,4}}Y=4\gamma^2((1\times\sigma_4)+(1\times \sigma_4^3)+(\sigma_2\times \sigma_4)+(\sigma_2\times \sigma_4^3)-4)\] which can be checked to equal
\begin{gather*}12\gamma^1(\sigma_2\times 1-1)\gamma^1(1\times \sigma_4-1)\gamma^1(1\times \sigma_4^3-1)+6\gamma^1(1\times \sigma_4-1)^4\\
-9\gamma^1(1\times \sigma_4^2-1)^3-4\gamma^1(\sigma_2\times 1 -1)^3-\gamma^1(\sigma_2\times \sigma_4^2-1)^4.\end{gather*}
After applying the Künneth formula in \thref{lem:elab}, this tells us that \(\hat{Y}\) restricts to \(0\) which is the unique lift of \(\mathrm{res}^G_{\mathrm{Ab}_2^{2,4}}Y\).

We know \(X\) restricts to \(\mathrm{Ab}^{8}\) as \[\mathrm{res}^G_{\mathrm{Ab}^{8}}X=\gamma^1(\sigma_8^4-1)^2\in \gr^3_{\mathrm{geom}}R(\mathrm{Ab}^8)\] which can be checked to equal 
\[-\gamma^1(\sigma_8^2-1)\gamma^1(\sigma_8^4-1)^2+\gamma^1(\sigma_8^2-1)^2\gamma^1(\sigma_8^4-1).\]
Comparing the computation of \(\gr^*_{\gamma}R(\mathrm{Ab}^{8})\cong \gr^*_{\mathrm{geom}}R(\mathrm{Ab}^{8})\) due to Guillot and Mináč in \cite[Proposition 3.4]{grcyc} with \thref{lem:elab},
we see \(CH^3(B\mathrm{Ab}^{8})\cong \gr^3_{\mathrm{geom}}R(\mathrm{Ab}^{8})\).
Thus \(\mathrm{res}^G_{\mathrm{Ab}^{8}}X\) lifts uniquely to \[\mathrm{res}^G_{\mathrm{Ab}^{8}}\hat{X}=-c_1(\sigma_8^2)c_1(\sigma_8^4)^2+c_1(\sigma_8^2)^2c_1(\sigma_8^4)=-32c_1(\sigma_8)^3+16c_1(\sigma_8)^3=0.\]

We know \(Y\) restricts to \(\mathrm{Ab}^{8}\) as \[\mathrm{res}^G_{\mathrm{Ab}^{8}}Y=\gamma^1(\sigma_8^4-1)^2+4\gamma^2(\sigma_8+\sigma_8^3+\sigma_8^5+\sigma_8^7-4)\]
which is equal to
\begin{gather*}
\mathrm{res}^G_{\mathrm{Ab}^{8}}Y=6\gamma^1(\sigma_8-1)\gamma^1(\sigma_8^3-1)\gamma^1(\sigma_8^5-1)\gamma^1(\sigma_8^7-1)\\
+\gamma^1(\sigma_8^2-1)^2\gamma^1(\sigma^6_8-1)-\gamma^1(\sigma_8-1)^2\gamma^1(\sigma_8^4-1)\\
-\gamma^1(\sigma_8-1)\gamma^1(\sigma^4_8-1)^2-\gamma^1(\sigma_8^4-1)^3.
\end{gather*}
Using the relations from \thref{lem:elab}, \(\mathrm{res}^G_{\mathrm{Ab}^{8}}Y\) lifts uniquely to \(\mathrm{res}^G_{\mathrm{Ab}^{8}}\hat{Y}=4c_1(\sigma_8)^3\).

We know \(X\) restricts to \(M_1\) as \(\mathrm{res}^G_{M_1}X=\gamma^1(g_{16}-1)^2\)
which is equal to \(-\gamma^1(g_{16}-1)\gamma^2(W_{1,16}-2).\)
Using \thref{lem:surjgrade3} and the fact \(H^3(BM_1,\mathbb{Z})\cong 0\) from \thref{thm:quatcohom} 
as computed by Hayami and Sanada we get \(CH^3(BM_1)\cong \gr_\mathrm{geom}^3R(M_1)\)
and thus \(\mathrm{res}^G_{M_1}X\) lifts uniquely to \[\mathrm{res}^G_{M_1}\hat{X}=c_1(g_{16})c_2(W_{1,16})\in CH^3(BM_1).\]

 We know \(Y\) restricts to \(M_1\) as
 \[\mathrm{res}^G_{M_1}Y=\gamma^1(f_{16}-1)^2+\gamma^1(g_{16}-1)^2+4\gamma^2(W_{1,16}+W_{3,16}-4)\]
which can be seen to equal
\begin{align*}
\mathrm{res}^G_{M_1}Y=&-\gamma^1(f_{16}-1)^3-\gamma^1(f_{16}\otimes g_{16}-1)^3-\gamma^2(W_{1,16}-2)\gamma^1(W_{2,16}-2)\\&+6\gamma^2(W_{1,16}-2)\gamma^2(W_{3,16}-2)
+\gamma^1(f_{16}-1)\gamma^2(W_{1,16}-2)-\gamma^1(f_{16}-1)^2\gamma^1(g_{16}-1)
\end{align*}
which means \(\mathrm{res}^G_{M_1}Y\) lifts uniquely to \(\mathrm{res}^G_{M_1}\hat{Y}=c_1(f_{16})c_2(W_{1,16})+c_1(g_{16})c_2(W_{1,16})\).

To compute the restriction to \(M_2\), we use the double coset formula to determine the two transfers appearing in \(X,Y\)  at the level of \(CH^3\). Note that \(M_2\) is a normal subgroup of \(G\)
whose only non-trivial coset \(uM_2\) acts on the relevant representations as
\[fg\times 1\mapsto f\times  1, W\times 1\mapsto W\times \sigma_2\] 
and thus on their Chern classes as
\[(c_1(f_8g_8)\otimes 1)^{uM_2}=(c_1(f_8)\otimes 1),(c_2(W_{1,8})\otimes 1)^{uM_2}= (c_2(W_{1,8})\otimes 1)+ (1\otimes c_1(\sigma_2)^2).\]
We get
\begin{align*}
    \mathrm{res}^G_{M_2}\circ \mathrm{tr}_{M_2}^{G}(-3(c_2(W_{1,8})c_1(f_8g_8)))=&-3(c_2(W_{1,8})c_1(f_8g_8)+(c_2(W_{1,8})c_1(f_8g_8))^{uM_2})\\=&(c_1(g_8)c_2(W_{1,8})\otimes 1)+(c_1(f_8)\otimes c_1(\sigma_2)^2).
\end{align*}

There is only one double coset of the form \(H\backslash G/M_2\), the trivial double coset. Thus 
\[\mathrm{res}^G_{M_2}\circ \mathrm{tr}_{H}^{G}=\mathrm{tr}_{H\cap M_2}^{M_2}\circ \mathrm{res}^H_{H\cap M_2}.\]
We can identify \(H\cap M_2\cong C_2\times C_4\) generated by \(uw, uwvuv^{-1}\)
and check via the character table in \cite[Section B.1]{zphd} that \[\mathrm{res}^H_{H\cap M_2}(c_2(U)(c_1(s)+c_1(t)+c_1(U))+c_1(s)c_1(t)(c_1(U)+c_1(s)))=2c_1(1\times \sigma_4)^3.\]
This means that 
\[\mathrm{tr}_{H\cap M_2}^{M_2}\circ \mathrm{res}^H_{H\cap M_2}(c_2(U)(c_1(s)+c_1(t)+c_1(U))+c_1(s)c_1(t)(c_1(U)+c_1(s)))=0\]
as \(CH^3(BM_2)\) is 2-torsion.

With this we get that \(\hat X,\hat Y\) both restrict to \((c_1(g_8)c_2(W_{1,8})\otimes 1)+(c_1(f_8)\otimes c_1(\sigma_2)^2)\) on \(M_2\).

\end{proof}
\begin{Lem}\thlabel{lem:deg3geom}

    \begin{align*}
        \gr_{\mathrm{geom}}^3R(G)&\cong \langle c_1(\rho)^3, c_1(c)^3, X,Y\rangle_{\mathbb{Z}/2\mathbb{Z}}\\
    &\cong (\mathbb{Z}/2\mathbb{Z})^4.
    \end{align*}
    Furthermore, 
    we can express
    \[c_3(\eta),c_1(\rho)c_2(\eta), c_1(b)c_2(\eta),c_1(c)c_2(\eta),c_1(\rho)c_1(c)^2\in \gr_{\mathrm{geom}}^3R(G)\]
    in terms of our generating set via the following degree 3 relations
    \begin{gather*}
        c_3(\eta)=0\\
        c_1(b)c_2(\eta)=c_1(\rho)c_2(\eta)=c_1(\rho)^3\\
        c_1(c)c_2(\eta)=c_1(c)^3\\
        c_1(\rho)c_1(c)^2=c_1(\rho)^3
    \end{gather*}
    and we can express 
    \begin{gather*}
        c_1(b)^3,c_1(b)^2c_1(\rho),c_1(b)^2c_1(c),c_1(b)c_1(\rho)^2,c_1(b)c_1(c)^2,c_1(b)c_1(\rho)c_1(c),c_1(\rho)^2c_1(c),\\
        \text{multiples of }c_2(\rho),\text{ multiples of } c_1(\eta)
    \end{gather*}
    in terms of our generating set via the following degree 1 and 2 relations
    \begin{gather*}
        c_1(b)c_1(c)=c_1(\rho)^2, c_1(\rho)^2=c_1(b)^2+4c_2(\eta),c_1(\rho)^2=c_1(b)c_1(\rho),\\
        c_1(\eta)=0, c_2(\rho)=c_1(\rho)^2+c_1(b)c_1(c)+2c_2(\eta)
    \end{gather*}
    together with the fact that \(CH^1(BG)\) is 2-torsion.
\end{Lem}
\begin{proof}
    We already know the degree 1 and 2 relations from \thref{lem:deg1} and \thref{lem:deg2geom}. 
    To show that \(c_3(\eta)\) vanishes, we compute from \thref{prop:repg} and the Whitney sum formula
    that
    \begin{align*}
    \gamma^3(\eta-4)&=\lambda^3(\eta)-2\lambda^2(\eta)+3\lambda^1(\eta)-4\\&=4\eta-2\lambda^2(\eta)-4\\
    &=-2\lambda^4(\eta)+2\lambda^3(\eta)-2\lambda^2(\eta)+2\lambda^1(\eta)-2\\
    &=-2\gamma^4(\eta-4).
    \end{align*}

    To show that \(X\) is 2-torsion, we apply the fact \(c_1(\rho)=c_1(a)\)
    from \thref{lem:deg1} to deduce from the relations in \thref{lem:deg2geom}
    \begin{gather*}
        \gamma^1(b-1)^2\equiv \gamma^1(a-1)\gamma^1(b-1)\mod F_{\mathrm{geom}}^3,\\
        \gamma^1(a-1)^2\equiv \gamma^1(b-1)\gamma^1(c-1)\mod F_{\mathrm{geom}}^3.
    \end{gather*}
    Now we apply them to see
    \begin{align*}
        2(\gamma^1(a-1)^2+\gamma^1(b-1)\gamma^1(c-1))&=4-4a+(2b-2)(c-1)\\
        &=-\gamma^1(a-1)^3-\gamma^1(b-1)^2\gamma^1(c-1)\\
        &\equiv -\gamma^1(a-1)(\gamma^1(a-1)^2+\gamma^1(b-1)\gamma^1(c-1))\mod F_{\mathrm{geom}}^4\\
        &\equiv 0 \mod F_{\mathrm{geom}}^4.
    \end{align*}

    Witnessing that \(Y\) is 2-torsion is a bit more difficult. We begin by observing
    \begin{equation}\label{eq:1}
        \gamma^2(\rho-2)^2=(a-\rho+1)^2=3+3a+b+ab-4\rho\in\Gamma^4\subseteq F_{\mathrm{geom}}^4,
    \end{equation}
    \begin{equation}\label{eq:2}
        \gamma^4(\eta-4)=3+b+c+abc+c\rho-2\eta\in\Gamma^4\subseteq F_{\mathrm{geom}}^4.
    \end{equation}
    Now we just need to prove \(2\gamma^1(a-1)^2+2\gamma^1(b-1)^2+8\gamma^2(\eta-4)\in F_{\mathrm{geom}}^4\).
    We compute 
    \begin{equation}\label{eq:3}
        2\gamma^1(a-1)^2+2\gamma^1(b-1)^2+8\gamma^2(\eta-4)=64-4a+4b+8c+8abc+8c\rho-24\eta
    \end{equation}
    and applying \eqref{eq:1} and \eqref{eq:2}, we can compute 
    \[2\gamma^1(a-1)^2+2\gamma^1(b-1)^2+8\gamma^2(\eta-4)-12\gamma^4(\eta-4)-\gamma^2(c\rho-2)^2\]
    to be
    \begin{gather*}25-7a-9b-4c-ab-4abc=\\-\gamma^1(b-1)\gamma^2(\rho-2)+\gamma^1(a-1)^4+\gamma^1(b-1)^4-\gamma^1(c-1)^3-\gamma^1(abc-1)^3.\end{gather*}
    From this we conclude that \(Y\) is 2-torsion if and only if \[-\gamma^1(b-1)\gamma^2(\rho-2)-\gamma^1(c-1)^3-\gamma^1(abc-1)^3\in F_{\mathrm{geom}}^4.\] This is equivalent to the relation
    \[c_1(b)c_2(\rho)+c_1(c)^3+c_1(abc)^3=c_1(b)c_2(\rho)+c_1(c)^3+(c_1(\rho)+c_1(b)+c_1(c))^3=0 \text{ in }\gr^3_{\mathrm{geom}}R(G)\]
    which in turn is equivalent to the relation \(c_1(b)c_1(c)^2=c_1(b)^2c_1(c)\) modulo the degree 2 relations determined in \thref{lem:deg2geom}.

    To show 
    \(c_1(b)c_1(c)^2=c_1(b)^2c_1(c)\),
    simply see
    \[\gamma^1(b-1)\gamma^1(c-1)^2=-2(b-1)(c-1)=\gamma^1(b-1)^2\gamma^1(c-1).\]
    Note that this relation is equivalent to the relation \(c_1(\rho)c_1(c)^2=c_1(\rho)^3\)
    modulo the degree 2 relations from \thref{lem:deg2geom}.

    To show \(c_1(b)c_2(\eta)=c_1(\rho)^3\), observe
    \begin{align*}
        \gamma^1(b-1)\gamma^2(\eta-4)=&(b-1)(1+b+c+abc+c\rho-3\eta+6)\\
        =&bc+ac+6b-c-abc-6\\
        =&-\gamma^1(b-1)^4+\gamma^1(b-1)\gamma^1(ac-1)\gamma^1(bc-1)-\gamma^1(b-1)^2\gamma^1(a-1)\\
        &-\gamma^1(b-1)\gamma^2(\rho-2)
    \end{align*}
    meaning
    \begin{align*}
        c_1(b)c_2(\eta)&=c_1(b)c_1(ac)c_1(bc)-c_1(b)^2c_1(a)-c_1(b)c_2(\rho).
    \end{align*}
    Identifying \(c_1(a)=c_1(\rho)\) and using the already known degree 2 relations, this reduces to \[c_1(b)c_2(\eta)=c_1(\rho)^3.\]
    
    Showing \(c_1(\rho)c_2(\eta)=c_1(\rho)^3\) is analogous after identifying \(c_1(\rho)=c_1(a)\). One can check
    \begin{align*}
        \gamma^1(a-1)\gamma^2(\eta-4)=&(a-1)(1+b+c+abc+c\rho-3\eta+6)\\
        =&ab+ac+bc+7a-b-c-abc-7\\
        =&-\gamma^1(a-1)^4+\gamma^1(ab-1)\gamma^1(ac-1)\gamma^1(b-1)-\gamma^1(b-1)^2\gamma^1(c-1)
    \end{align*}
    meaning \[c_1(\rho)c_2(\eta)=c_1(ab)c_1(ac)c_1(b)+c_1(b)^2c_1(c).\] Identifying \(c_1(a)=c_1(\rho)\) and using the already known degree 2 relations, this reduces to \[c_1(\rho)c_2(\eta)=c_1(\rho)^3.\]
    
    To verify \(c_1(c)c_2(\eta)=c_1(c)^3\) we see
        \begin{align*}
        \gamma^1(c-1)\gamma^2(\eta-4)=&(c-1)(1+b+c+abc+c\rho-3\eta+6)\\
        =&bc+ab+6c-b-abc-6-c\rho+\rho\\
           =&\gamma^1(c-1)\gamma^2(\rho-2)+\gamma^1(c-1)\gamma^1(ab-1)\gamma^1(bc-1)+\gamma^1(c-1)^3\\&-\gamma^1(c-1)^3\gamma^1(ac-1)
       \end{align*}
        which tells us \(c_1(c)c_2(\eta)=c_1(c)c_2(\rho)
            +c_1(c)^3+c_1(c)c_1(ab)c_1(bc)\) which gives us the desired statement modulo the known relations.
            It remains to show that these are all relations. In the proof of \thref{lem:restrict2} we saw
            \(\gr^3_{\mathrm{geom}}R(M)\cong CH^3(BM)\) for \(M=\mathrm{Ab}_1^{2,4},\mathrm{Ab}_2^{2,4},\mathrm{Ab}^{8}, M_1\)
            and \[\gr^3_{\mathrm{geom}}R(M_2)\cong CH^3(BM_2)/\langle c_1(1\times\sigma_2)^2c_1(f_8\times1), c_1(1\times\sigma_2)^2c_1(g_8\times1)\rangle_{\mathbb{Z}/2\mathbb{Z}}.\]
            This way we get a combined restriction map to the mentioned subgroups of the form
            \[\langle c_1(\rho)^3, c_1(c)^3, X,Y\rangle_{\mathbb{Z}/2\mathbb{Z}}\to \prod_{M\in\{\mathrm{Ab}_1^{2,4},\mathrm{Ab}_2^{2,4},\mathrm{Ab}^{8}, M_1, M_2\}} \gr_{\mathrm{geom}}^3 R(M)\]
            which can be computed to be injective via \cite{SAGEMATH}. Thus there cannot be more relations.
\end{proof}

\subsection{Degree 3 and Beyond}\label{sec:chow}
To lift our computation of \(\gr^3_{\mathrm{geom}}R(G)\) along the surjective map \[CH^3(BG)\to \gr^3_{\mathrm{geom}}R(G)\] to compute \(CH^3(BG)\), we will need some information on the first non-trivial differential in the 2-localized motivic Atiyah--Hirzebruch spectral sequence. For clarity we will now
write \(H_{\mathrm{sing}}^*(X,A)\) for singular cohomology and \(H^*_{\mathrm{mot}}(X,A(*))\) for motivic cohomology.
We will need the following theorem due to Voevodsky:
\begin{Thm}\thlabel{thm:motc2}
    Let \(X\) be a smooth scheme over \(\mathbb{C}\). Let \(\tau\) be a generator of \(H_\mathrm{mot}^{0}(\mathrm{Spec}(\mathbb{C}),\mathbb{Z}/2\mathbb{Z}(1))\cong \{\pm 1\}\). Then \(H_\mathrm{mot}^{*}(X\times BC_2,\mathbb{Z}/2\mathbb{Z}(*))\)
    is the bigraded algebra over \(H_\mathrm{mot}^{*}(X,\mathbb{Z}/2\mathbb{Z}(*))\) generated by \(x\)
    in bidegree (1,1) and \(y\coloneqq \beta x\) of bidegree (2,1) subject to the relation \(\tau y=x^2\).
\end{Thm}
Recall \(u,v,w\in G\) from the beginning of \autoref{sec:main} and denote by \(h_{(\lambda_1,\lambda_2,\lambda_3)}\colon G\to \{\pm 1\}\)
the representation 
\[u\mapsto (-1)^{\lambda_1}, v\mapsto (-1)^{\lambda_2}, w\mapsto (-1)^{\lambda_3}.\]
\begin{Lem}\thlabel{lem:surjgradeg}
    The image of the map \[\beta P^1\colon (\mathbb{Z}/2\mathbb{Z})^2\cong H_{\mathrm{sing}}^3(BG,\mathbb{Z})\to CH^3(BG)\to CH^3(BG)/2\]
    from \thref{lem:surjgrade3} is a subgroup of \(\langle c_1(\rho)^3+c_1(\rho)c_1(c)^2\rangle_{\mathbb{Z}/2\mathbb{Z}}\).
\end{Lem}
\begin{proof}
    The image of the map 
    \[\beta P^1\colon (\mathbb{Z}/2\mathbb{Z})^2\cong H_{\mathrm{sing}}^3(BG,\mathbb{Z})\to CH^3(BG)\]
    coincides with the image of the motivic power operation \(\beta\mathrm{P}^1\colon H^3(BG,\mathbb{Z}(2))\to H^6(BG,\mathbb{Z}(3))\), which is obtained from the mod \(2\) operations
    \begin{center}
    \begin{tikzcd}
        H_{\mathrm{mot}}^3(BG,\mathbb{Z}/2\mathbb{Z}(2))\ar["\mathrm{P}^1",r]& H_{\mathrm{mot}}^5(BG,\mathbb{Z}/2\mathbb{Z}(3))\ar["\beta",r]&H_{\mathrm{mot}}^6(BG,\mathbb{Z}(3)) 
    \end{tikzcd} 
    \end{center}
    by precomposing with reduction
    mod \(2\); see \cite[Lemma 15.11]{To14}. Our first goal will be to show that the image of this map modulo 2 can be expressed in terms involving only first Chern classes. To this end we show that every element in 
     \(H_{\mathrm{mot}}^3(BG,\mathbb{Z}/2\mathbb{Z}(2))\) decomposes into a sum of products of an element of bidegree (1,1) and an element of bidegree (2,1) and then the statement above follows from the Cartan formula for motivic power operations together with our previous computations.
     Once we know that the image of \(\beta P^1\) can be expressed in terms of first Chern classes
     we use \thref{lem:deg3geom} to show that there is only one relation governing \(\gr^3_\mathrm{geom} R(G)\cong \gr^3_\mathrm{geom} R(G)/2\) that
     can be expressed in terms of first Chern classes and need not hold in \(CH^3(BG)/2\).

    According to the computation by Green and King in \cite[Group number 44 of order 32]{cohom} 
    \(H_{\mathrm{sing}}^*(BG,\mathbb{Z}/2\mathbb{Z})\) is the \(\mathbb{Z}/2\mathbb{Z}\)-algebra generated by \(a_{1,1},b_{1,0},b_{1,2}\) in degree 1, \(a_{5,6},b_{5,5}\) in degree 5 and \(c_{8,10}\) in degree 8
    subject to the relations
    \begin{gather*}
    a_{1,1}b_{1,0},
    b_{1,0}b_{1,2}^2+a_{1,1}^3,
    a_{1,1}^3b_{1,2}^2,
    b_{1,0}a_{5,6},\\
    a_{1,1}b_{5,5},
    b_{1,2}^2b_{5,5}+a_{1,1}^2a_{5,6},
    a_{5,6}b_{5,5},\\
    a_{5,6}^2+a_{1,1}b_{1,2}^4a_{5,6}+a_{1,1}^2b_{1,2}^8+a_{1,1}^2b_{1,2}^3a_{5,6}
      +c_{8,10}a_{1,1}^2,
    b_{5,5}^2+c_{8,10}b_{1,0}^2.
    \end{gather*}
    
    From this we can gather \[H^3_{\mathrm{sing}}(BG,\mathbb{Z}/2\mathbb{Z})\cong \langle a_{1,1}^3,b_{1,0}^3,b_{1,2}^3,a_{1,1}b_{1,2}^2,a_{1,1}^2b_{1,2}, b_{1,0}^2b_{1,2}\rangle_{\mathbb{Z}/2\mathbb{Z}}\cong (\mathbb{Z}/2\mathbb{Z})^6.\]
    In particular all elements in degree 3 decompose into a sum of products of degree 1 elements.
    Furthermore, we know that the group
    \[CH^1(BG)/2\cong (\mathbb{Z}/2\mathbb{Z})^3\]
    consists of the first Chern classes of all representations \(G\to\{\pm1\}\)
    and the elements of
    \[H^1_{\mathrm{mot}}(BG,\mathbb{Z}/2\mathbb{Z}(1))\cong H^1_{\mathrm{sing}}(BG,\mathbb{Z}/2\mathbb{Z})\]
    classify the homomorphisms \(G\to\{\pm1\}\). Using this, we want to determine six linearly independent products 
    of the form 
    \[(\text{bidegree (1,1) element})\cup(\text{first Chern class})\]
    in \(H^3_{\mathrm{mot}}(BG,\mathbb{Z}/2\mathbb{Z}(2))\).
    Denote the class of bidegree (1,1) given by a homomorphism \(f\colon G\to\{\pm1\}\)
    as \([f]\).
    Take the classes 
    \begin{gather*} [h_{(0,0,1)}]\cup c_1(h_{(0,0,1)}),[h_{(0,1,0)}]\cup c_1(h_{(0,0,1)}),[h_{(0,0,1)}]\cup c_1(h_{(0,1,0)}),\\
    [h_{(1,0,0)}]\cup c_1(h_{(1,0,0)}),[h_{(0,0,1)}]\cup c_1(h_{(1,0,0)}),[h_{(0,1,0)}]\cup c_1(h_{(0,1,0)}).
    \end{gather*}
    Let \(H\times C_2\leq G\) be a subgroup isomorphic to a direct product with \(C_2\).
    
    We identify \(H_\mathrm{mot}^{*}(B(H\times C_2),\mathbb{Z}/2\mathbb{Z}(*))\) with the algebra 
    over \(H_\mathrm{mot}^{*}(B(H),\mathbb{Z}/2\mathbb{Z}(*))\) generated by \(x,y\) as in \thref{thm:motc2}.
    We use the fact that the cycle class map from motivic cohomology to singular cohomology commutes with pullbacks to describe restrictions of the classes above to \(H^3_{\mathrm{mot}}(B(H\times C_2),\mathbb{Z}/2\mathbb{Z}(2))\) in terms of classes \([f],c_1(f),x,y\) for \(f\colon H\to \{\pm 1\}\).
    Note that we can identify \(x\) with the bidegree (1,1) class given by the standard representation \(\sigma_2\) of \(C_2\) and \(y=c_1(\sigma_2)\). We see the classes above restrict to \(H\times C_2=\mathrm{Ab}^{2,4}_1\) as
    \begin{gather*} [h_{(0,0,1)}]\cup c_1(h_{(0,0,1)})\mapsto 0,[h_{(0,1,0)}]\cup c_1(h_{(0,0,1)})\mapsto 0,\\ [h_{(0,0,1)}]\cup c_1(h_{(0,1,0)})\mapsto 0,
    [h_{(1,0,0)}]\cup c_1(h_{(1,0,0)})\mapsto xy,\\
    [h_{(0,0,1)}]\cup c_1(h_{(1,0,0)})\mapsto [\sigma_4^2]\cup y,[h_{(0,1,0)}]\cup c_1(h_{(0,1,0)})\mapsto 0.
    \end{gather*}
    They restrict to \(H\times C_2=M_2\) 
    \begin{gather*} [h_{(0,0,1)}]\cup c_1(h_{(0,0,1)})\mapsto xy,[h_{(0,1,0)}]\cup c_1(h_{(0,0,1)})\mapsto [g_8]\cup y,\\ [h_{(0,0,1)}]\cup c_1(h_{(0,1,0)})\mapsto x\cup c_1(g_8),
    [h_{(1,0,0)}]\cup c_1(h_{(1,0,0)})\mapsto 0,\\
    [h_{(0,0,1)}]\cup c_1(h_{(1,0,0)})\mapsto 0,[h_{(0,1,0)}]\cup c_1(h_{(0,1,0)})\mapsto 0.
    \end{gather*}
    
    We will now use the restriction to show that a certain set of six classes of bidegree (3,2) 
    is linearly independent.
    We see that the kernel of the combined restriction map to \(\mathrm{Ab}^{2,4}_1,M_2\) applied to the free \(\mathbb{Z}/2\mathbb{Z}\)-module 
    \begin{gather*} V\coloneq\langle [h_{(0,0,1)}]\cup c_1(h_{(0,0,1)}),[h_{(0,1,0)}]\cup c_1(h_{(0,0,1)}),[h_{(0,0,1)}]\cup c_1(h_{(0,1,0)}),\\
    [h_{(1,0,0)}]\cup c_1(h_{(1,0,0)}),[h_{(0,0,1)}]\cup c_1(h_{(1,0,0)}),[h_{(0,1,0)}]\cup c_1(h_{(0,1,0)})\rangle_{\mathbb{Z}/2\mathbb{Z}}
    \end{gather*}
    is the submodule generated by 
    \([h_{(0,1,0)}]\cup c_1(h_{(0,1,0)})\). By the well-definedness of the restriction map, the obvious map
    \[V\to H_{\mathrm{mot}}^3(BG,\mathbb{Z}/2\mathbb{Z}(2))\]
    is injective if we can show that \([h_{(0,1,0)}]\cup c_1(h_{(0,1,0)})\) is non-zero.
    
    The facts that the integral \(\beta\) is a differential and that the Bockstein of a Chern class vanishes give us in the integral motivic cohomology that
    \[\beta([h_{(0,1,0)}]\cup c_1(h_{(0,1,0)}))=\beta([h_{(0,1,0)}])\cup c_1(h_{(0,1,0)})\]
    so if \([h_{(0,1,0)}]\cup c_1(h_{(0,1,0)})\) is zero then \(\beta([h_{(0,1,0)}])\) 
    lies in the kernel of the right multiplication by \(c_1(h_{(0,1,0)})=c_1(\rho)+c_1(b)\). By \thref{lem:deg2geom}, this kernel
    is the \(\mathbb{Z}/2\mathbb{Z}\)-module generated by \(c_1(b)\). We know \(\beta([h_{(0,1,0)}])\) is non-zero because \([h_{(0,1,0)}]\) is not in the image of
    the reduction
    \[H_{\mathrm{mot}}^1(BG,\mathbb{Z}/4\mathbb{Z}(1))\to H_{\mathrm{mot}}^1(BG,\mathbb{Z}/2\mathbb{Z}(1))\]
    as \(h_{(0,1,0)}\colon G\to \mathbb{Z}/2\mathbb{Z}\) does not factor through \(\mathbb{Z}/4\mathbb{Z}\). It is also not equal to \(c_1(b)\), as \(c_1(b)\) restricts 
    to a non-zero term on \(\mathrm{Ab}^{2,4}_1\) but \([h_{(0,1,0)}]\) restricts to zero.
    This gives us that \([h_{(0,1,0)}]\cup c_1(h_{(0,1,0)})\) is non-zero and the six classes of bidegree \((3,2)\) that generate \(V\) are actually linearly independent in \(H_{\mathrm{mot}}^3(BG,\mathbb{Z}/2\mathbb{Z}(2))\). By the Beilinson--Lichtenbaum Conjecture, the cycle class map
    \(H_{\mathrm{mot}}^3(BG,\mathbb{Z}/2\mathbb{Z}(2))\to H_{\mathrm{sing}}^3(BG,\mathbb{Z}/2\mathbb{Z})\)
    is injective. The group on the right hand side is a \(\mathbb{Z}/2\mathbb{Z}\)-module of rank 6 and thus our linearly independent set is even a basis. We can conclude that \(H_{\mathrm{mot}}^3(BG,\mathbb{Z}/2\mathbb{Z}(2))\) is generated by  terms of the form
    \[(\text{bidegree (1,1) element})\cup(\text{first Chern class}).\]
    The Cartan formula and the fact that the Bockstein of a Chern class vanishes tell us that the image of
    \[\beta P^1\colon H_{\mathrm{mot}}^3(BG,\mathbb{Z}(2))\to CH^3(BG)/2\]
    consists of sums of cup products of the form
    \[\beta(\text{degree (1,1) element})\cup(\text{first Chern class})^2+\beta P^1(\text{degree (1,1) element})\cup (\text{first Chern class}).\]
    The image of \(\beta\) in \(CH^1(BG)/2\) consists only of first Chern classes. The image of \(\beta P^1\) (here \(\beta\) is the integral Bockstein)
    in \(CH^2(BG)\) is 2-torsion and thus consists of sums of twofold products of first Chern classes and a multiple of \(4c_2(\eta)\)
    by \thref{lem:deg2geom}.
    From this we can conclude that the image of \(\beta P^1\) in \(CH^2(BG)/2\) and by the Cartan formula also
    the image in \(CH^3(BG)/2\) can be expressed in terms of first Chern classes.

    The image of \(\beta P^1\) in \(CH^3(BG)\) is the kernel of \(CH^3(BG)\to \gr^3_{\mathrm{geom}}R(G),\) i.e. the image gives rise to new degree 3 relations
    in the algebra \(\gr^*_\mathrm{geom} R(G)\) which do not hold in \(CH^*(BG)\).
    By the argument above, such relations could be expressed entirely in terms of first Chern classes and multiples of 2. By \thref{lem:deg3geom}, \(c_1(\rho)^3=c_1(c)^2c_1(\rho)\) is the only new relation 
    in \(\gr^3_\mathrm{geom} R(G)\cong \gr^3_\mathrm{geom} R(G)/2\) which can be expressed entirely in terms of first Chern
    classes. This proves the lemma.
    \end{proof}

\begin{Thm}\thlabel{thm:main2}
\(CH^*(BG)/2\) is the graded \(\mathbb{F}_2\)-algebra generated by \(c_1(\rho),c_1(b),c_1(c)\) in degree 1, \(c_2(\eta)\)
in degree 2, \(\hat X,\hat Y\) in degree 3 and \(c_4(\eta)\) in degree 4, with \(\hat{X},\hat{Y}\) not generated by Chern classes and
\begin{align*}
    \hat X\coloneqq &\mathrm{tr}_H^G(-3(c_2(U)(c_1(s)+c_1(t)+c_1(U))+c_1(s)c_1(t)(c_1(U)+c_1(s))))\\
    &-\mathrm{tr}_{M_2}^G(-3(c_2(W)c_1(fg)))\\
    &+c_1(c)^3+c_1(abc)^3+c_1(a)^3+c_1(b)c_1(c)^2+c_1(a)c_1(c)^2\\   
    \hat Y\coloneqq & \mathrm{tr}_{M_2}^G(-3c_2(W)c_1(fg))+ c_1(c)^3+c_1(abc)^3+c_1(a)^3+c_1(a)c_1(c)^2\\
\end{align*}
subject to the relations of degree 2
\begin{gather*}
    c_1(b)^2 + c_1(b)c_1(c), c_1(\rho)c_1(b) + c_1(b)c_1(c), c_1(\rho)^2+c_1(b)c_1(c),
\end{gather*}
of degree 3
\begin{gather*}
  c_1(c)^3 + c_1(c)c_2(\eta),
 c_1(b)c_1(c)^2 + c_1(b)c_2(\eta),
 c_1(\rho)c_1(c)^2 + c_1(\rho)c_2(\eta),
\end{gather*}
of degree 4
\begin{gather*}
     c_1(\rho)\hat Y + c_1(b)\hat Y,
 c_1(b)\hat{X} + c_1(c)\hat{X} + c_1(b)\hat Y + c_1(c)\hat Y,\\
 c_1(\rho)\hat{X} + c_1(b)\hat{X},\\
c_1(b)c_1(c)c_2(\eta) + c_1(b)\hat Y,\\
 c_1(c)^2c_2(\eta) + c_2(\eta)^2,
\end{gather*}
of degree 5
\begin{gather*}
 c_1(c)^2\hat Y + c_2(\eta)\hat Y,
  c_1(c)^2\hat{X} + c_2(\eta)\hat{X}, \\
\end{gather*}
of degree 6
\begin{gather*}
c_1(b)c_2(\eta)\hat Y  + \hat Y^2,
 c_1(c)c_2(\eta)\hat{X} + c_1(c)c_2(\eta)\hat Y + \hat{X}\hat Y + \hat Y^2,\\
 c_1(b)c_1(c)c_4(\eta)  + \hat{X}^2 + \hat Y^2.\\
\end{gather*}

\end{Thm}
\begin{proof}

Using \cite{SAGEMATH}, we can compute the kernel of the combined restriction maps 
\[\mathbb{Z}[c_1(\rho),c_1(b),c_1(c),c_2(\eta),c_4(\eta),\hat{X},\hat Y]\to\prod_{M\in  \{\mathrm{Ab}^{2,4}_1,\mathrm{Ab}^{2,4}_2,\mathrm{Ab}^{2,4}_3,\mathrm{Ab}^{8},M_1,M_2\}} CH^*(BM)\]
and take its sum with the principal ideal generated by 2 to get an ideal \(I\). We consider this sum of ideals rather than the kernel by itself because we only consider \(CH^*(BG)/2\) but the restriction modulo 2 turns out to not be injective in degree 2.

We will now show that the cycle class map 
\[CH^i(BG)/2\to H^{2i}(BG,\mathbb{Z})/2 \]
is injective for \(i=1,2,3\), which is equivalent to 
\[CH^i(BG)/2\to H^{2i}(BG,\mathbb{Z}/2\mathbb{Z})\]
being injective. From this we will get via \thref{Kor:detect4} that it is injective in all degrees.
This we use to show that the generating set stated in the theorem actually generates \(CH^*(BG)/2\) by comparing with \(H^{2*}(BG,\mathbb{Z})/2\).

Denote the graded subring of \(CH^*(BG)/2\) generated by 
\[c_1(\rho),c_1(b),c_1(c),c_2(\eta),c_4(\eta),\hat{X},\hat Y\]
as \(\mathrm{Sub}^*(BG)/2\leq CH^*(BG)/2\)
and note that there exists a surjective map
\[\mathrm{Sub}^*(BG)/2 \to \mathbb{Z}[c_1(\rho),c_1(b),c_1(c),c_2(\eta),c_4(\eta),\hat{X},\hat Y]/I\]
by the well-definedness of the restriction map.
In particular, \[\mathbb{Z}[c_1(\rho),c_1(b),c_1(c),c_2(\eta),c_4(\eta),\hat{X},\hat Y]/I\] is a subquotient of
\(CH^*(BG)/2\).

Using \thref{lem:deg1} and \thref{lem:deg2geom}
we have that \(CH^i(BG)/2\to H^{2i}(BG,\mathbb{Z})/2\)
is injective in degrees 1,2 and \(\mathrm{Sub}^i(BG)/2=CH^i(BG)/2\) in these degrees.
Furthermore all degree 3 relations in the generating set of \(I\) hold in \(\gr_{\mathrm{geom}}^3 R(G)\cong \gr_{\mathrm{geom}}^3 R(G)/2\)
as shown in \thref{lem:deg3geom}. Denote by \(A\) the degree 3 part of \[\mathbb{Z}[c_1(\rho),c_1(b),c_1(c),c_2(\eta),c_4(\eta),\hat{X},\hat Y]/I.\] 
By our observation above, the map \[ \mathrm{Sub}^3(BG)/2\to \gr_{\mathrm{geom}}^3 R(G)/2\]
factors through \(A\) and the kernel of \(A\to\gr_{\mathrm{geom}}^3 R(G)/2\) is the subgroup generated by the relation \[c_1(\rho)c_1(c)^2+c_1(\rho)^3.\] It is a priori unclear whether the surjection  \(\mathrm{Sub}^3(BG)/2\to A\) might have a non-trivial kernel, but \thref{lem:surjgradeg} guarantees \(\mathrm{Sub}^3(BG)/2\cong A\). It is now straightforward to check
\[\mathrm{Sub}^3(BG)/2\to\prod_{M\in  \{\mathrm{Ab}^{2,4}_1,\mathrm{Ab}^{2,4}_2,\mathrm{Ab}^{8},M_1,M_2\}} CH^3(BM)/2\]
is injective and as the cycle class map is injective for all \(M\) considered,
we get that \[\mathrm{Sub}^3(BG)/2\to H^6(BG,\mathbb{Z})/2\] is injective as well.
We can compute \(\mathrm{Sub}^3(BG)/2\cong(\mathbb{Z}/2\mathbb{Z})^5\) using \cite{SAGEMATH}
and using \cite{HAP} compute \(H^6(BG,\mathbb{Z})/2\) to be of the same form.
This means \(\mathrm{Sub}^3(BG)/2=CH^3(BG)/2\) and \(CH^3(BG)/2\to H^6(BG,\mathbb{Z})/2\)
is an isomorphism.

Using \cite{GAP4}, one easily checks that the centralizer of every non-central abelian subgroup of \(G\)
is a subgroup of a conjugate of one of the groups \(\mathrm{Ab}^{2,4}_1,\mathrm{Ab}^{2,4}_2,\mathrm{Ab}^{8},M_1,M_2\), all of which admit an injective mod 2 cycle class map by \thref{lem:elab}
and \thref{prop:chowq}. Thus, by \thref{Kor:detect4}, \(CH^*(BG)/2\to H^{2*}(BG,\mathbb{Z})/2\) is injective.

Using \cite{HAP} one gets \[H^{8}(BG,\mathbb{Z})/2\cong (\mathbb{Z}/2\mathbb{Z})^6,H^{10}(BG,\mathbb{Z})/2\cong (\mathbb{Z}/2\mathbb{Z})^8,H^{12}(BG,\mathbb{Z})/2\cong (\mathbb{Z}/2\mathbb{Z})^9.\]
If the running time of \texttt{group\_cohomology} with integral coefficients is too long, which happened to us for degree 12, we recommend using it with \(\mathbb{F}_2\)-coefficients instead. This is enough data to determine the \(2\)-rank of the integral cohomology groups via the long exact sequence coming from \[\begin{tikzcd}
    \mathbb{Z}\ar[r,"\cdot 2"]&\mathbb{Z}\ar[r,"\mod 2"] &\mathbb{Z}/2\mathbb{Z}.
\end{tikzcd}\]

Likewise, for
\[R^*\coloneq\mathbb{Z}[c_1(\rho),c_1(b),c_1(c),c_2(\eta),c_4(\eta),\hat{X},\hat Y]/I,\] 
we can compute
\[R^4\cong (\mathbb{Z}/2\mathbb{Z})^6,R^5\cong (\mathbb{Z}/2\mathbb{Z})^8,R^6 \cong (\mathbb{Z}/2\mathbb{Z})^9.\] We know that \(R^*\) is a subquotient of \(CH^*(BG)/2\),
so by the injectivity of the cycle class map we get \(R^i\cong CH^i(BG)/2\) for \(i=4,5,6\).
As \(I\) is generated by relations up to degree 6, we get that \(R^*\) is a subring
of \(CH^*(BG)/2\).
By \thref{thm:reg} and \thref{thm:faithgens} we get that \(CH^*(BG)/2\) is generated by elements up to degree 6, which means \(R^*\cong CH^*(BG)/2\).
\end{proof}
   \sloppy
\printbibliography

@article{Ch20,
title = {Graded Character Rings of Finite Groups},
journal = {J. Algebra},
volume = {549},
pages = {291-318},
year = {2020},
author = {Chetard, Béatrice I.}
}

@manual{GAP4,
    shorthand = "GAP4",
    organization = "The GAP~Group",
    title        = "{GAP -- Groups, Algorithms, and Programming,
                    Version 4.12.1}",
    year         = 2022,
    url          = "https://www.gap-system.org",
    }

@misc{ HAP,   author =           {Ellis, Graham},   title =            {{HAP}, Homological Algebra Programming, {V}ersion 1.47},   month =            {Aug},   year =             {2022},   note =             {GAP package},   howpublished =     {\url{{https://gap-packages.github.io/hap}}},   printedkey =       {Ell22} }

@manual{SAGEMATH,
    Shorthand = {SAGE},
  Key          = {SageMath},
  Author       = {{The Sage Developers}},
  Title        = {{S}ageMath, the {S}age {M}athematics {S}oftware {S}ystem ({V}ersion 10.9)},
  note         = {{\tt https://www.sagemath.org}},
  Year         = {2026}
}

@article{Zi10,
    author = {Zibrowius, Marcus},
    title = "{The \(\gamma\)-Filtration on the Witt Ring of a Scheme}",
    journal = {Q. J. Math. },
    volume = {69},
    number = {2},
    pages = {549-583},
    year = {2018},
    month = {6},
}

@book{To14, place={Cambridge}, series={Cambridge Tracts in Mathematics}, title={Group Cohomology and Algebraic Cycles}, publisher={Cambridge University Press}, author={Totaro, Burt}, year={2014}, collection={Cambridge Tracts in Mathematics}}

@misc{cohom,
  author       = {Green, David J. and King, Simon},
  title        = {The Cohomology of Finite p-Groups},
  howpublished = {\url{https://users.fmi.uni-jena.de/cohomology/}},
  year         = {2015},
  date= {2026/02/19}
}

@misc{GGCR, 
    title={gamma\_graded\_character\_rings}, 
    author={Ziegler, Alexander}, 
    year={2025}, 
    howpublished={Available at "\url{https://github.com/a1exziegler/gamma_graded_character_rings}"},
}

@inproceedings {toold,
    AUTHOR = {Totaro, Burt},
     TITLE = {The {C}how Ring of a Classifying Space},
 BOOKTITLE = {Algebraic {$K$}-theory ({S}eattle, {WA}, 1997)},
    SERIES = {Proc. Sympos. Pure Math.},
    VOLUME = {67},
     PAGES = {249--281},
 PUBLISHER = {Amer. Math. Soc., Providence, RI},
      YEAR = {1999},
      ISBN = {0-8218-0927-X},
   MRCLASS = {14C15 (14L30 55N91)},
  MRNUMBER = {1743244},
MRREVIEWER = {Dan\ Edidin},
}

@article{MorVo,
    author = {Morel, Fabien and Voevodsky, Vladimir},
    title = {$A^1$-Homotopy Theory of Schemes},
    journal = {Publ. Math., Inst. Hautes Étud. Sci},
    year = {1999},
    volume = {90},
    Pages = {45-143}
}

@article{KaMe,
    author = {Karpenko, Nikita A. and Merkurjev, Alexander S.},
    title = "{Chow Filtration on Representation Rings of Algebraic Groups}",
    journal = {Int. Math. Res. Not. },
    volume = {2021},
    number = {9},
    pages = {6691-6716},
    year = {2021},
    month = {05},
}

@Misc{ahss,
  title={K-theory and Motivic Cohomology of Schemes, I},
  author={Levine, Marc},
  howpublished = {Available at \url{http://www.esaga.uni-due.de/marc.levine/pub/}},
  year={2004}
}

@article{diff,
author={Yagunov, Serge},
year ={2007},
title ={On some Differentials in the Motivic Cohomology Spectral Sequence},
journal= {MPIM Preprint},
url = {https://archive.mpim-bonn.mpg.de/id/eprint/4036/1/preprint_2007_153.pdf}
}

@article{quat,
author = {Takao Hayami and Katsunori Sanada},
title = {Cohomology Ring of the Generalized Quaternion Group with Coefficients in an Order},
journal = {Commun. Algebra},
volume = {30},
number = {8},
pages = {3611--3628},
year = {2002},
}

@article{PreXX,
    author = {Ziegler, Alexander},
    title = {The Chow Ring of the 2-Sylow Subgroup of GL(4,2)},
    journal = {arXiv Preprint},
    year = {2026}
}

@article{grcyc, title={Milnor K-theory and the Graded Representation Ring}, volume={13}, number={3}, journal={J. K-Theory}, author={Guillot, Pierre and Miná\v c, Ján}, year={2014}, pages={447–480}}

@book{motcohom,
  title={Lecture Notes on Motivic Cohomology},
  author={Mazza, Carlo and Voevodsky, Vladimir and Weibel, Charles A.},
  volume={2},
  year={2006},
  publisher={American Mathematical Society}
}

@article{powop,
author={Voevodsky, Vladimir},
title={Reduced Power Operations in Motivic Cohomology},
journal={Publ. Math., Inst. Hautes Étud. Sci. },
volume={98}, 
year={2003}, 
pages={1-57},
}

@article{BelLi,
author={Voevodsky, Vladimir},
title={On Motivic Cohomology with $Z/l$-Coefficients},
journal={Annals of Math.},
volume={174},
year={2011},
pages={401–438}
}

@phdthesis{zphd,
  title={Computing Chow Rings of Classifying Spaces from Representation Rings},
  author={Ziegler, Alexander},
  year={2026},
  school={Bergische Universität Wuppertal}
}

@misc{ SmallGrp,   author =           {Besche,  Hans  U. and Eick, Bettina and O'Brien,  Eamonn and Horn,                       Max},   title =            {{SmallGrp},  The  GAP  Small Groups Library, {V}ersion                       1.5.3},   month =            {May},   year =             {2023},   note =             {GAP package},   howpublished =     {\href       {https://gap-packages.github.io/smallgrp/}                       {\texttt{https://gap\texttt{\symbol{45}}packages.github.io/}\discretionary                       {}{}{}\texttt{smallgrp/}}},  Shorthand =      {BEOH23} }

@article{add,
  title={Addendum to the paper: The Chow Rings of \(G_2\) and \(\mathrm{Spin}(7)\)},
  author={Guillot, Pierre},
  year={2008},
  volume={619},
  pages={233-235},
  publisher={De Gruyter},
  journal={J. Reine Angew. Math.}
}

@article{Ati61,
    author  = {Atiyah, Michael F.},
    title   = {Characters and cohomology of finite groups},
    journal = {Publ. Math. Inst. Hautes Études Sci.},
    volume  = {9},
    year    = {1961},
    pages   = {23--64},
    doi     = {10.1007/BF02698718}
}

\end{document}